\documentclass[11pt]{article}
\usepackage[a4paper,margin=1in]{geometry}
\usepackage[T1]{fontenc}
\usepackage{lmodern}
\usepackage{amsmath,amssymb,amsthm,mathtools,xcolor}
\usepackage[round]{natbib}
\usepackage{booktabs,graphicx,placeins,array}
\usepackage{caption}
\usepackage{microtype}
\usepackage{authblk}
\usepackage[hidelinks]{hyperref}
\allowdisplaybreaks

\numberwithin{equation}{section}
\theoremstyle{plain}
\newtheorem{theorem}{Theorem}[section]

\newtheorem{lemma}{Lemma}[section]
\newtheorem{assumption}{Assumption}[section]

\newcommand{\R}{\mathbb{R}}
\newcommand{\M}{\mathcal{M}}
\newcommand{\Sph}{\mathbb{S}}
\newcommand{\E}{\mathrm{E}}
\newcommand{\Prob}{\mathrm{P}}
\newcommand{\Var}{\mathrm{Var}}
\newcommand{\pto}{\xrightarrow{p}}
\newcommand{\dto}{\xrightarrow{d}}
\newcommand{\one}{\mathbf{1}}
\newcommand{\dM}{d_{\mathcal{M}}}
\newcommand{\iM}{\iota_{\mathcal{M}}}
\newcommand{\Exp}{\operatorname{Exp}}
\newcommand{\Log}{\operatorname{Log}}
\newcommand{\Hess}{\operatorname{Hess}}
\newcommand{\tr}{\operatorname{tr}}
\newcommand{\CI}{\mathrm{CI}}
\newcommand{\hCV}{h_{\mathrm{CV}}}

\title{Pointwise confidence intervals and bandwidth selection for kernel density and regression estimation on Riemannian manifolds}
\author[1]{Junseok Lee\thanks{These authors contributed equally to this work.}}
\author[2]{Sangha Ryu\protect\footnotemark[1]}
\author[1]{Juyeop Lee\protect\footnotemark[1]}
\author[1,3]{Jeong Min Jeon\thanks{Corresponding author. Email: \href{mailto:jm.jeon@snu.ac.kr}{jm.jeon@snu.ac.kr}.}}
\affil[1]{Department of Statistics, Seoul National University, South Korea}
\affil[2]{Department of Mathematical Sciences, Seoul National University, South Korea}
\affil[3]{School of Transdisciplinary Innovations, Seoul National University, South Korea}
\date{}

\begin{document}
\maketitle

\begin{abstract}
We construct pointwise confidence intervals for the density and the regression function on a compact connected Riemannian manifold without boundary, based on the geodesic kernel density estimator and the geodesic Nadaraya--Watson estimator. We establish the asymptotic normality of both estimators and show that the resulting confidence intervals have asymptotically correct coverage under undersmoothing. To construct data-driven bandwidths for undersmoothing, we derive the asymptotic properties of the cross-validated bandwidths for both estimators. These results are of interest in their own right. Simulation studies on the circle and the sphere, together with applications to real data, illustrate the finite-sample performance of the proposed confidence intervals and the effect of undersmoothing.
\end{abstract}



\section{Introduction}\label{sec:intro}

Data taking values in Riemannian manifolds arise in many fields. In directional statistics, observations often take values on the unit circle or the unit sphere \citep{MardiaJupp2000,LeyVerdebout2017}. Examples of circular data include wind directions and cyclic time variables such as the time of day and the day of the year. Examples of spherical data include paleomagnetic directions \citep{FisherLewisEmbleton1987}, the locations of sunspots on the Sun, the locations where typhoons form on the Earth and the epicenters of earthquakes. Other Riemannian manifolds also arise as sample spaces in a variety of applications. For example, pairs of protein backbone dihedral angles take values on the torus \citep{MardiaTaylorSubramaniam2007}, and crystal orientations can be represented by elements of the rotation group $\mathrm{SO}(3)$, which consists of the $3\times3$ orthogonal matrices with determinant 1 \citep{BinghamNordmanVardeman2009}.
Such data are often recorded in coordinates, but treating these coordinates as Euclidean vectors can be misleading. For example, if a point on the sphere is represented by its longitude and latitude and treated as a vector in $\R^2$, distances are distorted, especially near the poles, and two nearby points with longitudes close to $180^\circ$ and $-180^\circ$ are regarded as far apart. Hence, statistical methods for such data need to take the geometry of the manifold into account, for example, by using the geodesic distance and the Riemannian volume measure instead of the Euclidean distance and the Lebesgue measure.

Kernel density estimation for directional data was studied by \citet{HallWatsonCabrera1987} and \citet{BaiRaoZhao1988}, and it was extended to the torus by \citet{DiMarzioPanzeraTaylor2011}. For general Riemannian manifolds, \citet{Hendriks1990} used Fourier series expansions for density estimation, and \citet{Pelletier2005} proposed a kernel density estimator based on the geodesic distance. \citet{HenryRodriguez2009Density} established strong uniform consistency and asymptotic normality of this kernel density estimator, and \citet{Pelletier2006} proposed the corresponding regression estimator and derived its bias and variance. Other developments include robust nonparametric regression \citep{HenryRodriguez2009Regression} and local linear regression \citep{ChengWu2013} for manifold-valued predictors, nonparametric regression for directional data \citep{DiMarzio2014} and additive regression for Hilbertian responses and manifold-valued predictors \citep{Jeon2021}. These works mainly focused on estimation rather than statistical inference. Recently, \citet{Jeon2022} and \citet{Jeon2024} studied
density estimation and regression on Lie groups and
hyperspheres, respectively. They constructed confidence intervals for densities and regression functions based on Fourier series expansions, for data with or without measurement error.
To the best of our knowledge, however, confidence intervals based on kernel smoothing have not been studied for densities and real-valued regression functions on general Riemannian manifolds.

In this paper, we fill this gap. We construct confidence intervals for the density and the regression function at a given point of a general compact connected Riemannian manifold without boundary, based on the geodesic kernel density estimator of \citet{Pelletier2005} and the geodesic Nadaraya--Watson estimator of \citet{Pelletier2006}. To this end, we show that the leading smoothing biases of the estimators have the same forms as in the Euclidean case, with the Laplacian replaced by the Laplace--Beltrami operator. We also establish the asymptotic normality of both estimators. Since the estimators are biased, a confidence interval based on the asymptotic normality has asymptotically correct coverage only when the bias is negligible relative to the standard deviation. For Euclidean data, this is achieved by undersmoothing or by bias correction, whose effects on coverage accuracy were studied by \citet{Hall1992} and \citet{CalonicoCattaneoFarrell2018}. In addition, the asymptotic variance needs to be estimated consistently, and the bandwidth needs to be carefully chosen from the data.

We use undersmoothing and show that plug-in estimators of the asymptotic variances are consistent. For the choice of the bandwidth, we study $L$-fold cross-validation with fixed $L\geq2$, namely least squares cross-validation \citep{Rudemo1982,Bowman1984} for density estimation and cross-validation based on the prediction error for regression. We show that the cross-validated bandwidths are of order $n^{-1/(d+4)}$, where $d$ is the dimension of the underlying manifold. This is the order of the bandwidth that minimizes the asymptotic mean integrated squared error, so that the cross-validated bandwidths do not undersmooth. Multiplying them by $n^{-\gamma}$ for a suitable $\gamma>0$, however, yields bandwidths that undersmooth.
\citet{TsurutaSagae2020} and \citet{ChaconEtAl2026} also studied least squares cross-validation for kernel density estimation on the circle and on hyperspheres, respectively, and derived the asymptotic properties of the cross-validated bandwidth. Both works use kernels based on the squared chordal distance and the leave-one-out criterion. In contrast, our results cover $L$-fold cross-validation with the geodesic kernel on general Riemannian manifolds, as well as cross-validation for regression.

The rest of the paper is organized as follows. Section~\ref{sec:prelim} introduces basic notions in Riemannian geometry. Section~\ref{sec:density} presents the density estimator, its asymptotic normality and the confidence interval for the density, and Section~\ref{app:cv} studies the order of the cross-validated bandwidth in density estimation. Sections~\ref{sec:regression} and~\ref{app:cv_reg} present the corresponding results for regression. Section~\ref{sec:numerical} reports the simulation studies and real-data applications, and the Appendix contains all proofs.

\section{Preliminaries on Riemannian manifolds}\label{sec:prelim}

Let $\M$ be a compact connected $d$-dimensional Riemannian manifold without boundary, where $d\in\mathbb N$. Examples include the hyperspheres $\Sph^d:=\{s\in\R^{d+1}:\|s\|=1\}$, tori $\Sph^1\times\cdots\times\Sph^1$, planar shape spaces \citep{LeKendall1993, Stocker2023} and special orthogonal groups ${\rm SO}(k):=\{s\in\mathbb{R}^{k\times k}:s~\text{is an orthogonal matrix with determinant 1}\}$. In this section, we introduce the notions in Riemannian geometry that are needed to define and analyze our estimators. We refer to \citet{Lee2018} for their formal definitions.

Let $T_p\M$ denote the tangent space of $\M$ at $p\in\M$. It is a $d$-dimensional vector space equipped with an inner product $\langle\cdot,\cdot\rangle_p$, and we write $\|\cdot\|_p$ for the induced norm.
Let $\dM$ denote the geodesic distance on $\M$, that is, the length of the shortest curve on $\M$ joining two points, and write $B_\M(p,r):=\{q\in\M:\dM(p,q)<r\}$ for $r>0$. A geodesic is a constant-speed curve on $\M$ whose sufficiently short parts are the shortest curves on $\M$ between their endpoints. Geodesics are straight lines in a Euclidean space, whereas they run along great circles on $\Sph^d$. For $z\in T_p\M$, let $\gamma_{p,z}:[0,1]\to\M$ denote the geodesic satisfying $\gamma_{p,z}(0)=p$ and $\dot\gamma_{p,z}(0)=z$. It has constant speed $\|z\|_p$. The Riemannian exponential map $\Exp_p:T_p\M\to\M$ is defined by $\Exp_p(z):=\gamma_{p,z}(1)$, which is the point reached by traveling a distance $\|z\|_p$ from $p$ along the geodesic in the direction of $z$. The injectivity radius $\mathrm{inj}(p)$ at $p$ is the supremum of all $r>0$ such that the restriction of $\Exp_p$ to $\{z\in T_p\M:\|z\|_p<r\}$ is a smooth bijection onto its image with a smooth inverse. Since $\M$ is compact, its global injectivity radius $\iM:=\inf_{p\in\M}\mathrm{inj}(p)$ is positive \citep[Lemma~6.16]{Lee2018}. Moreover, $\Exp_p$ maps $\{z\in T_p\M:\|z\|_p<\iM\}$ bijectively onto $B_\M(p,\iM)$, and
\begin{equation}\label{eq:distance}
 \dM(p,\Exp_p(z))=\|z\|_p,\quad \|z\|_p<\iM,
\end{equation}
which follow from \citet[Corollaries~6.12 and~6.13]{Lee2018}.
Hence, the Riemannian logarithmic map $\Log_p:=\Exp_p^{-1}:B_\M(p,\iM)\to\{z\in T_p\M:\|z\|_p<\iM\}$ is well defined. For $q\in B_\M(p,\iM)$, we call $\Log_p(q)$ the normal coordinates of $q$ centered at $p$.

Hereafter, we simply identify $T_p\M$ with $\R^d$ through an orthonormal basis of $T_p\M$, so that the normal coordinates are vectors in $\R^d$ and $\|\cdot\|_p$ becomes the Euclidean norm $\|\cdot\|$.
For $\M=\Sph^d$, it holds that $T_p\Sph^d=\{z\in\R^{d+1}:z^\top p=0\}$, $\langle z,w\rangle_p=z^\top w$ for $z,w\in T_p\Sph^d$, $d_{\Sph^d}(p,q)=\arccos(p^\top q)$, $\iota_{\Sph^d}=\pi$ and
\[
 \Exp_p(z)=
\begin{cases}
p,\quad &z=0,\\
\cos(\|z\|)\,p+\sin(\|z\|)\,\frac{z}{\|z\|},\quad &z\neq0.
\end{cases}
\]

Let $V$ denote the Riemannian volume measure on $\M$. For $\M=\Sph^1$ and $\Sph^2$, $V$ is the arc-length measure and the surface-area measure, respectively. For $q\in B_\M(p,\iM)$, let $\theta_p(q)$ denote the absolute value of the Jacobian determinant of $\Exp_p$ at $\Log_p(q)$, computed with respect to orthonormal bases of $T_p\M$ and $T_q\M$. By the expression of the Riemannian volume measure in local coordinates \citep[Equation~(6)]{Pelletier2005}, it holds that
\begin{equation}\label{eq:volume_density}
 \int_\M\phi(q)\,dV(q)=\int_{\|z\|<\iM}\phi(\Exp_p(z))\,\theta_p(\Exp_p(z))\,dz
\end{equation}
for every integrable function $\phi$ on $\M$ that vanishes outside $B_\M(p,\iM)$. The function $\theta_p$ is smooth and positive on $B_\M(p,\iM)$, and it holds that
\begin{equation}\label{eq:theta_properties}
 \theta_p(p)=1,\quad \theta_p(q)=\theta_q(p),
\end{equation}
where the first and second identities follow from \citet[Proposition~5.19(d)]{Lee2018} and \citet[Lemma~6.12]{Besse1978}, respectively.
For $\M=\Sph^d$, it holds that
\[
 \theta_p(q)=\left(\frac{\sin\dM(p,q)}{\dM(p,q)}\right)^{d-1},\quad 0<\dM(p,q)<\pi,
\]
which follows from \citet[Theorem~10.14]{Lee2018}. In particular, we have
$\theta_p(q)=1$ for $q\neq-p$ and $\M=\Sph^1$. Explicit expressions of these notions for other manifolds can be found in \citet{FalorsiEtAl2019} and \citet{Jeon2021}.

For a function $\phi$ on $\M$ that is twice continuously differentiable near $p$, let $\psi_p(z):=\phi(\Exp_p(z))$ denote $\phi$ written in normal coordinates centered at $p$. Let $\nabla\phi(p)\in T_p\M$ and $\Hess\phi(p)$ denote the Riemannian gradient and Hessian of $\phi$ at $p$, respectively, and define the Laplace--Beltrami operator by $\Delta\phi(p):=\tr(\Hess\phi(p))$. Then, it holds that
\begin{equation}\label{eq:normal_derivatives}
 \nabla\phi(p)=\nabla\psi_p(0),\quad
 \Delta\phi(p)=\tr (D^2\psi_p(0))=\sum_{j=1}^d\frac{\partial^2\psi_p}{\partial z_j^2}(0),
\end{equation}
where $\nabla\psi_p(0)$ and $D^2\psi_p(0)$ denote the usual gradient vector and Hessian matrix of $\psi_p$ at $0$ \citep[Equation~(2.14), Example~4.22 and Proposition~5.24]{Lee2018}.

\section{Confidence intervals in density estimation}\label{sec:density}

We introduce the geodesic kernel density estimator, establish its asymptotic normality and construct an asymptotic confidence interval for the density at a fixed point $p\in\M$.

Let $X,X_1,\ldots,X_n$ be i.i.d.\ $\M$-valued random variables with density $f$ with respect to $V$. Let $K:[0,\infty)\to[0,\infty)$ be a bounded measurable function that vanishes on $(1,\infty)$ and satisfies $\int_{\R^d}K(\|z\|)\,dz=1$. For a bandwidth $h\in(0,\iM)$ and $p,q\in\M$, define the kernel weight
\begin{equation}\label{eq:weight}
 K_h(p,q):=
 \begin{cases}
 \dfrac{1}{h^d\,\theta_p(q)}\,K\left(\dfrac{\dM(p,q)}{h}\right), & \dM(p,q)\leq h,\\[3mm]
 0, & \dM(p,q)>h.
 \end{cases}
\end{equation}
By \eqref{eq:distance} and \eqref{eq:weight}, it holds that $K_h(p,\Exp_p(z))=h^{-d}K(\|z\|/h)/\theta_p(\Exp_p(z))$ for $\|z\|\leq h$. Hence, \eqref{eq:volume_density} and the change of variables $z\mapsto hz$ give
\begin{equation}\label{eq:cancellation}
 \int_\M K_h(p,q)\,\phi(q)\,dV(q)=\int_{\|z\|\leq1}K(\|z\|)\,\phi(\Exp_p(hz))\,dz
\end{equation}
for every integrable function $\phi$ on $\M$. In particular, $\int_\M K_h(p,q)\,dV(q)\equiv1$.
Using this kernel weight, \citet{Pelletier2005} proposed the geodesic kernel density estimator
\[
 \hat{f}(p):=\frac1n\sum_{i=1}^nK_h(p,X_i).
\]
Note that $\int_\M \hat{f}(p)\,dV(p)=1$ since $K_h(p,q)=K_h(q,p)$ by \eqref{eq:theta_properties}. We use this estimator to construct an asymptotic confidence interval for $f(p)$. To this end, we first establish its asymptotic normality under the following assumptions.

\begin{assumption}\label{ass:density}
The density $f$ is twice continuously differentiable on a neighborhood of $p$, and $f(p)>0$.
\end{assumption}

\begin{assumption}\label{ass:bandwidth}
The bandwidth $h$ satisfies $h\to0$ and $nh^d\to\infty$.
\end{assumption}

Define
\[
 \mu_2(K):=\frac1d\int_{\R^d}\|z\|^2K(\|z\|)\,dz,\quad B_f(p):=\mu_2(K)\Delta f(p)/2,\quad R(K):=\int_{\R^d}K(\|z\|)^2\,dz.
\]

\begin{theorem}\label{thm:density}
Under Assumption~\ref{ass:density}, it holds that
\begin{equation}\label{eq:density_bias}
 \E(\hat{f}(p))-f(p)=h^2B_f(p)+o(h^2)~\text{as }h\to0.
\end{equation}
If Assumption~\ref{ass:bandwidth} further holds, then
\begin{equation}\label{eq:density_clt_smoothed}
 \sqrt{nh^d}(\hat{f}(p)-\E(\hat{f}(p)))\dto N(0,f(p)R(K)).
\end{equation}
If $nh^{d+4}\to0$ further holds, then
\begin{equation}\label{eq:density_clt_true}
 \sqrt{nh^d}(\hat{f}(p)-f(p))\dto N(0,f(p)R(K)).
\end{equation}
\end{theorem}

\citet{HenryRodriguez2009Density} also obtained \eqref{eq:density_bias} and \eqref{eq:density_clt_smoothed} under slightly stronger conditions, namely that
$K$ is Lipschitz continuous and $nh^{d+4}$ converges to a certain finite limit. The additional condition $nh^{d+4}\to0$ for \eqref{eq:density_clt_true} corresponds to undersmoothing. It makes the leading bias $h^2B_f(p)$ negligible relative to the standard deviation since $\sqrt{nh^d}\,h^2B_f(p)=(nh^{d+4})^{1/2}B_f(p)$.

For $0<\alpha<1$, let $z_{1-\alpha/2}$ denote the $(1-\alpha/2)$-quantile of the standard normal distribution. Define
\[
 \hat{s}_f(p):=\left(\frac{\hat{f}(p)R(K)}{nh^d}\right)^{1/2}
\]
and
\[
 \CI_f(p):=\bigl[\hat{f}(p)-z_{1-\alpha/2}\,\hat{s}_f(p),\hat{f}(p)+z_{1-\alpha/2}\,\hat{s}_f(p)\bigr].
\]

\begin{theorem}\label{cor:density_ci}
Suppose that Assumptions~\ref{ass:density} and~\ref{ass:bandwidth} hold and that $nh^{d+4}\to0$. Then, $\Prob(f(p)\in\CI_f(p))\to1-\alpha$.
\end{theorem}

Theorem~\ref{cor:density_ci} shows that $\CI_f(p)$ is an asymptotic $100(1-\alpha)\%$ confidence interval for $f(p)$ under undersmoothing. In the next section, we introduce a data-driven bandwidth
for undersmoothing.

\section{Order of the cross-validated bandwidth in density estimation}\label{app:cv}

Let $L\geq2$ be a fixed integer. We show that the bandwidth selected by $L$-fold least squares cross-validation is of order $n^{-1/(d+4)}$. Let $I_1,\ldots,I_L$ be a partition of $\{1,\ldots,n\}$ that satisfies $|n_\ell-n/L|<1$, where $n_\ell$ denotes the number of elements of $I_\ell$. For $\ell=1,\ldots,L$, let $m_\ell:=n-n_\ell$ and
\[
 \hat{f}_{-\ell}(q):=\frac{1}{m_\ell}\sum_{j\notin I_\ell}K_h(q,X_j),\quad q\in\M,
\]
which is the estimator based on the observations outside the $\ell$th fold. The $L$-fold least squares cross-validation criterion is
\[
 \mathrm{CV}(h):=\sum_{\ell=1}^L\frac{n_\ell}{n}\left(\int_\M\hat{f}_{-\ell}(q)^2\,dV(q)-\frac{2}{n_\ell}\sum_{i\in I_\ell}\hat{f}_{-\ell}(X_i)\right).
\]
Since $X_i$ is independent of $\hat{f}_{-\ell}$ for $i\in I_\ell$, it holds that
\[
 \E(\mathrm{CV}(h))+\int_\M f(q)^2\,dV(q)=\sum_{\ell=1}^L\frac{n_\ell}{n}\,\E\left(\int_\M(\hat{f}_{-\ell}(q)-f(q))^2\,dV(q)\right).
\]
In other words, $\mathrm{CV}(h)$ estimates the mean integrated squared error up to a term that does not depend on $h$. We introduce the following assumption.

\begin{assumption}\label{ass:cv}\leavevmode
\begin{itemize}
    \item[(a)] The density $f$ is twice continuously differentiable on $\M$ and is not constant.
    \item[(b)] The kernel $K$ is Lipschitz continuous on $[0,\infty)$, and $K(0)>0$.
    \item[(c)] The bandwidth is selected over $\mathcal H_n:=[a_n,b]$, where $0<b<\iM$ is fixed and $a_n\to0$ satisfies $na_n^d\to\infty$ and $n^{1/(d+4)}a_n\to0$.
\end{itemize}
\end{assumption}

Under Assumption~\ref{ass:cv}(a), it holds that $\int_\M B_f(q)^2\,dV(q)>0$, as shown in Lemma~\ref{lem:cv_bias}(b). Also, $\mathrm{CV}(h)$ is continuous in $h\in\mathcal H_n$ under Assumption~\ref{ass:cv}(b), so that it has a minimizer over $\mathcal H_n$, say $\hCV$. Assumption~\ref{ass:cv}(c) ensures that $nh^d\to\infty$ uniformly over $h\in\mathcal H_n$ and that $a_n$ is of smaller order than $n^{-1/(d+4)}$, which is the order of the bandwidth that minimizes the asymptotic mean integrated squared error. For example, $a_n=n^{-\delta}$ with $1/(d+4)<\delta<1/d$ satisfies (c).

\begin{theorem}\label{thm:cv}
Under Assumption~\ref{ass:cv}, it holds that
\[
 n^{1/(d+4)}\hCV\pto\left(\frac{d\cdot R(K)}{4(1-1/L)\int_\M B_f(q)^2\,dV(q)}\right)^{1/(d+4)}.
\]
In particular, $\hCV$ is of order $n^{-1/(d+4)}$ in probability.
\end{theorem}

By Theorem~\ref{thm:cv}, the bandwidth $h=\hCV\cdot n^{-\gamma}$ with $0<\gamma<4/(d(d+4))$ satisfies Assumption~\ref{ass:bandwidth} and $nh^{d+4}\to0$ in probability. Note that the coverage result in Theorem~\ref{cor:density_ci} is established for deterministic bandwidths, whereas this bandwidth is data-driven.

\section{Confidence intervals in regression}\label{sec:regression}

We present the regression counterparts of the results in Section~\ref{sec:density}. Let $(X_1,Y_1),\ldots,(X_n,Y_n)$ be i.i.d.\ copies of $(X,Y)$, where $X$ is the $\M$-valued random variable with density $f$ in Section~\ref{sec:density} and $Y$ is a real-valued response. Define the regression function and the conditional variance function by
\[
 m(q):=\E(Y| X=q),\quad \sigma^2(q):=\Var(Y| X=q),\quad q\in\M.
\]
With the kernel weight $K_h$ in \eqref{eq:weight}, \citet{Pelletier2006} proposed the geodesic Nadaraya--Watson estimator
\[
 \hat{m}(p):=\sum_{i=1}^nW_i(p)Y_i,\quad W_i(p):=\frac{K_h(p,X_i)}{\sum_{j=1}^nK_h(p,X_j)}.
\]
Hereafter, we set $0/0:=0$. We also use this estimator to construct an asymptotic confidence interval for $m(p)$. We consider the following assumption.

\begin{assumption}\label{ass:regression}
The density $f$ is continuously differentiable on a neighborhood $U$ of $p$ with $f(p)>0$, and the regression function $m$ is twice continuously differentiable on $U$. Also, $\sigma^2$ is continuous at $p$ with $\sigma^2(p)>0$, and $\sup_{q\in U}\E(|Y|^{2+\eta}| X=q)<\infty$ for some $\eta>0$.
\end{assumption}

Define
\[
 B_m(p):=\frac{\mu_2(K)}{2}\left(\Delta m(p)+\frac{2\langle\nabla m(p),\nabla f(p)\rangle_p}{f(p)}\right).
\]
The first term of $B_m(p)$ has the same form as $B_f(p)$. The second term vanishes if $\nabla m(p)=0$ or $\nabla f(p)=0$.

\begin{theorem}\label{thm:regression}
Under Assumption~\ref{ass:regression}, it holds that
\begin{equation}\label{eq:reg_bias}
 \frac{\E(K_h(p,X)Y)}{\E(K_h(p,X))}-m(p)=h^2B_m(p)+o(h^2)~\text{as }h\to0.
\end{equation}
If Assumption~\ref{ass:bandwidth} further holds, then
\begin{equation}\label{eq:reg_clt_smoothed}
 \sqrt{nh^d}\left(\hat{m}(p)-\frac{\E(K_h(p,X)Y)}{\E(K_h(p,X))}\right)\dto N\left(0,\frac{\sigma^2(p)R(K)}{f(p)}\right).
\end{equation}
If $nh^{d+4}\to0$ further holds, then
\begin{equation}\label{eq:reg_clt_true}
 \sqrt{nh^d}(\hat{m}(p)-m(p))\dto N\left(0,\frac{\sigma^2(p)R(K)}{f(p)}\right).
\end{equation}
\end{theorem}

Here, the asymptotic variance $\sigma^2(p)R(K)/f(p)$ is large when $\sigma^2(p)$ is large or $f(p)$ is small, that is, when the responses near $p$ are noisy or few observations fall near $p$. We estimate $(\sigma^2(p)R(K)/(nh^d\,f(p)))^{1/2}$ by
\[
 \hat{s}_m(p):=\left(\frac{\hat{\sigma}^2(p)R(K)}{nh^d\,\hat{f}(p)}\right)^{1/2},
\]
where
\[
 \hat{\sigma}^2(p):=\sum_{i=1}^nW_i(p)(Y_i-\hat{m}(p))^2.
\]
Define
\[
 \CI_m(p):=\bigl[\hat{m}(p)-z_{1-\alpha/2}\,\hat{s}_m(p),\hat{m}(p)+z_{1-\alpha/2}\,\hat{s}_m(p)\bigr].
\]

\begin{theorem}\label{cor:reg_ci}
Under Assumptions~\ref{ass:bandwidth} and~\ref{ass:regression}, it holds that $\hat{\sigma}^2(p)\pto\sigma^2(p)$. If $nh^{d+4}\to0$ further holds, then $\Prob(m(p)\in\CI_m(p))\to1-\alpha$.
\end{theorem}

As in the density case, $\CI_m(p)$ is an asymptotic $100(1-\alpha)\%$ confidence interval for $m(p)$ under undersmoothing. In the next section, we introduce a data-driven bandwidth for undersmoothing.

\section{Order of the cross-validated bandwidth in regression}\label{app:cv_reg}

We show that the bandwidth selected by $L$-fold cross-validation is also of order $n^{-1/(d+4)}$. Let $L$, $I_\ell$, $n_\ell$, $m_\ell$ and $\hat{f}_{-\ell}(q)$ be as in Section~\ref{app:cv}. For $\ell=1,\ldots,L$, let
\[
 \hat{m}_{-\ell}(q):=
\frac{\sum_{j\notin I_\ell}K_h(q,X_j)Y_j}
{m_\ell\hat{f}_{-\ell}(q)},\quad q\in\M.
\]
This is the geodesic Nadaraya--Watson estimator based on the observations outside the $\ell$th fold. The $L$-fold cross-validation criterion is
\[
 \mathrm{CV}_m(h):=\frac1n\sum_{\ell=1}^L\sum_{i\in I_\ell}(Y_i-\hat{m}_{-\ell}(X_i))^2.
\]
Let $\epsilon:=Y-m(X)$. Since $(X_i,Y_i)$ is independent of $\hat{m}_{-\ell}$ for $i\in I_\ell$ and $\E(\epsilon|X)=0$, it holds that
\[
 \E(\mathrm{CV}_m(h))-\E(\epsilon^2)=\sum_{\ell=1}^L\frac{n_\ell}{n}\,\E\left(\int_\M(\hat{m}_{-\ell}(q)-m(q))^2f(q)\,dV(q)\right).
\]
Hence, $\mathrm{CV}_m(h)$ estimates the mean integrated squared error weighted by $f$ up to a term that does not depend on $h$. We introduce the following assumption.

\begin{assumption}\label{ass:cv_reg}\leavevmode
\begin{itemize}
 \item[(a)] The density $f$ is continuously differentiable and positive on $\M$.
 \item[(b)] The regression function $m$ is twice continuously differentiable on $\M$ and is not constant. Also, $\sigma^2$ is continuous on $\M$ and is not identically zero.
 \item[(c)] $\sup_{q\in\M}\E(Y^4|X=q)<\infty$.
 \item[(d)] The bandwidth is selected over $\mathcal H_n=[a_n,b]$, where $0<b<\iM$ is fixed and $a_n\to0$ satisfies $na_n^d/\log n\to\infty$ and $n^{1/(d+4)}a_n\to0$.
\end{itemize}
\end{assumption}

Under Assumptions~\ref{ass:cv_reg}(a) and \ref{ass:cv_reg}(b), it holds that $\int_\M B_m(q)^2f(q)\,dV(q)>0$, as shown in Lemma~\ref{lem:cv_reg_bias}(b). Compared with Assumption~\ref{ass:cv}(c), Assumption~\ref{ass:cv_reg}(d) has the additional factor $\log n$, which we use to control the random denominator of $\hat{m}_{-\ell}(X_i)$ uniformly over $i\in I_\ell$ and $h\in\mathcal H_n$.

\begin{theorem}\label{thm:cv_reg}
Under Assumptions~\ref{ass:cv}(b) and \ref{ass:cv_reg}, the probability that $\mathrm{CV}_m(h)$ has a minimizer over $h\in\mathcal H_n$ tends to one. For such a minimizer $\hCV$, it holds that
\[
 n^{1/(d+4)}\hCV\pto\left(\frac{d\cdot R(K)\int_\M\sigma^2(q)\,dV(q)}{4(1-1/L)\int_\M B_m(q)^2f(q)\,dV(q)}\right)^{1/(d+4)}.
\]
In particular, $\hCV$ is of order $n^{-1/(d+4)}$ in probability.
\end{theorem}

By Theorem~\ref{thm:cv_reg}, the bandwidth $h=\hCV\cdot n^{-\gamma}$ with $0<\gamma<4/(d(d+4))$ also satisfies Assumption~\ref{ass:bandwidth} and $nh^{d+4}\to0$ in probability. 

\section{Finite-sample performance}\label{sec:numerical}

We examine the finite-sample performance of $\CI_f(p)$ and $\CI_m(p)$ on $\Sph^1$ and $\Sph^2$ through simulations and real-data examples. \citet{Jeon2024} also constructed confidence intervals for densities and regression functions on $\Sph^d$ using Fourier series expansions and asymptotic normality. Since these confidence intervals also apply to data without measurement error, we include them in the comparison. We refer to the confidence intervals and estimators of \citet{Jeon2024} simply as JVK. Note that the proposed confidence intervals are not limited to $\Sph^1$ and $\Sph^2$ but apply to general compact connected Riemannian manifolds without boundary, whereas JVK is designed for $\Sph^d$.

For the proposed method, we use the kernel $K(t)=c_d(1-t^2)\one(t\leq1)$ with $c_1=3/4$ and $c_2=2/\pi$, which satisfies the conditions in Section~\ref{sec:density} and Assumption~\ref{ass:cv}(b). For this kernel, $R(K)=3/5$ if $d=1$ and $R(K)=4/(3\pi)$ if $d=2$. We select $\hCV$ by 10-fold least squares cross-validation for density estimation and by 10-fold cross-validation for regression over the grid $\{0.05,0.10,\ldots,3.00\}$. We use bandwidths of the form $\hCV \cdot n^{-\gamma}$, where $\gamma\in\{1/20,2/15\}$ on $\Sph^1$ and $\gamma\in\{1/30,1/12\}$ on $\Sph^2$. These choices of $\gamma$ are motivated by the theoretical order $n^{-1/(d+4)}$ of $\hCV$ in Theorems~\ref{thm:cv} and~\ref{thm:cv_reg}. For comparison, we also report the results with $\hCV$. We select the integer-valued tuning parameter of JVK
by 10-fold least squares cross-validation for density
estimation and by 10-fold cross-validation for regression
over $\{1,\ldots,30\}$. We compare $95\%$ confidence intervals.

\subsection{Simulation study}\label{subsec:simulation}

We generate $X$ from the von Mises--Fisher distribution on $\Sph^d$ with concentration parameter 1 and mean direction $\mu$, where $\mu=(1,0)^\top$ for $d=1$ and $\mu=(1,1,1)^\top/\sqrt3$ for $d=2$. Its density $f$ is proportional to $\exp(\mu^\top x)$, so that $f$ is largest at $\mu$ and smallest at $-\mu$. We generate $Y$ from the model
\[
 Y=\log(2+X^{(1)})+\epsilon,
\]
where $X^{(1)}$ is the first coordinate of $X$ and $\epsilon\sim N(0,0.5^2)$ is independent of $X$. We consider $n\in\{500,1000,2000\}$ and $1000$ Monte Carlo replications. For each $p\in\{\mu,-\mu\}$, we compute the coverage rate and average length of the $1000$ confidence intervals for $f(p)$ and those for $m(p)$.

\begin{table}[!htb]
\centering
\caption{Coverage rate and average length of the 95\% confidence intervals on $\Sph^1$ for varying $n$ based on 1000 Monte Carlo samples.}
\label{tab:sim_S1}
\footnotesize
\setlength{\tabcolsep}{3pt}
\begin{tabular}{cc*{2}{>{\centering\arraybackslash}p{1.35cm}*{2}{>{\centering\arraybackslash}p{1.8cm}}>{\centering\arraybackslash}p{1.35cm}}}
\toprule
 & & \multicolumn{4}{c}{Coverage rate} & \multicolumn{4}{c}{Average length}\\
\cmidrule(lr){3-6}\cmidrule(lr){7-10}
$n$ & $p$ & $\hCV$ & $\hCV \cdot n^{-1/20}$ & $\hCV \cdot n^{-2/15}$ & JVK & $\hCV$ & $\hCV \cdot n^{-1/20}$ & $\hCV \cdot n^{-2/15}$ & JVK\\
\midrule
\addlinespace[0.5em]
\multicolumn{10}{l}{\textit{Density}}\\
\addlinespace[0.4em]
500 & $\mu$ & 0.829 & 0.934 & 0.962 & 0.888 & 0.0958 & 0.1131 & 0.1477 & 0.0749 \\
 & $-\mu$ & 0.949 & 0.953 & 0.938 & 0.880 & 0.0367 & 0.0423 & 0.0540 & 0.0421 \\
\addlinespace
1000 & $\mu$ & 0.832 & 0.940 & 0.956 & 0.865 & 0.0731 & 0.0876 & 0.1174 & 0.0551 \\
 & $-\mu$ & 0.939 & 0.951 & 0.931 & 0.899 & 0.0278 & 0.0326 & 0.0429 & 0.0303 \\
\addlinespace
2000 & $\mu$ & 0.855 & 0.953 & 0.963 & 0.857 & 0.0555 & 0.0676 & 0.0932 & 0.0395 \\
 & $-\mu$ & 0.946 & 0.948 & 0.938 & 0.900 & 0.0210 & 0.0251 & 0.0343 & 0.0216 \\
\midrule
\addlinespace[0.5em]
\multicolumn{10}{l}{\textit{Regression}}\\
\addlinespace[0.4em]
500 & $\mu$ & 0.903 & 0.935 & 0.946 & 0.931 & 0.1461 & 0.1687 & 0.2162 & 0.1520 \\
 & $-\mu$ & 0.882 & 0.900 & 0.915 & 0.937 & 0.3724 & 0.4321 & 0.5460 & 0.6785 \\
\addlinespace
1000 & $\mu$ & 0.914 & 0.947 & 0.951 & 0.931 & 0.1098 & 0.1294 & 0.1715 & 0.1109 \\
 & $-\mu$ & 0.884 & 0.914 & 0.913 & 0.907 & 0.2853 & 0.3396 & 0.4489 & 0.4748 \\
\addlinespace
2000 & $\mu$ & 0.911 & 0.941 & 0.962 & 0.927 & 0.0829 & 0.0994 & 0.1356 & 0.0818 \\
 & $-\mu$ & 0.897 & 0.926 & 0.943 & 0.914 & 0.2175 & 0.2632 & 0.3585 & 0.3403 \\
\bottomrule
\end{tabular}
\end{table}

Table~\ref{tab:sim_S1} shows the results on $\Sph^1$. For density estimation, the coverage rates of the proposed intervals with $\hCV$ are close to 0.95 at $-\mu$ but well below 0.95 at $\mu$. With the smaller bandwidths $\hCV \cdot n^{-1/20}$ and $\hCV \cdot n^{-2/15}$, the coverage rates at $\mu$ become close to 0.95, and those at $-\mu$ stay close to or slightly below 0.95. In contrast, the coverage rates of JVK are below 0.95 at both points. For regression, the coverage rates of the proposed intervals are below 0.95 at both points with $\hCV$, and they tend to increase as the bandwidth decreases. The coverage rates of JVK are somewhat below 0.95 at both points.

The low coverage rates of the proposed confidence intervals for
$f(\mu)$ with $\hCV$ can be explained by the bias of $\hat{f}(\mu)$. For the von Mises--Fisher density with concentration parameter 1, we have $|\Delta f(p)|=d\cdot f(p)$ for $p\in\{\mu,-\mu\}$. Hence, the absolute value of the leading bias of $\hat{f}(p)$ is proportional to $f(p)$, whereas its asymptotic standard deviation is proportional to $f(p)^{1/2}$. Since $f(\mu)>f(-\mu)$, the bias relative to the standard deviation is larger in absolute value at $\mu$ than at $-\mu$. Under undersmoothing, the bias becomes negligible relative to the standard deviation at both points. The undercoverage of JVK may have a similar cause, since the tuning parameter selected by cross-validation may not satisfy the conditions for asymptotically correct coverage in \citet{Jeon2024}.

\begin{table}[!htb]
\centering
\caption{Coverage rate and average length of the 95\% confidence intervals on $\Sph^2$ for varying $n$ based on 1000 Monte Carlo samples.}
\label{tab:sim_S2}
\footnotesize
\setlength{\tabcolsep}{3pt}
\begin{tabular}{cc*{2}{>{\centering\arraybackslash}p{1.35cm}*{2}{>{\centering\arraybackslash}p{1.8cm}}>{\centering\arraybackslash}p{1.35cm}}}
\toprule
 & & \multicolumn{4}{c}{Coverage rate} & \multicolumn{4}{c}{Average length}\\
\cmidrule(lr){3-6}\cmidrule(lr){7-10}
$n$ & $p$ & $\hCV$ & $\hCV \cdot n^{-1/30}$ & $\hCV \cdot n^{-1/12}$ & JVK & $\hCV$ & $\hCV \cdot n^{-1/30}$ & $\hCV \cdot n^{-1/12}$ & JVK\\
\midrule
\addlinespace[0.5em]
\multicolumn{10}{l}{\textit{Density}}\\
\addlinespace[0.4em]
500 & $\mu$ & 0.568 & 0.792 & 0.917 & 0.672 & 0.0543 & 0.0680 & 0.0943 & 0.0418 \\
 & $-\mu$ & 0.921 & 0.936 & 0.928 & 0.649 & 0.0224 & 0.0268 & 0.0352 & 0.0282 \\
\addlinespace
1000 & $\mu$ & 0.565 & 0.815 & 0.923 & 0.869 & 0.0431 & 0.0551 & 0.0788 & 0.0339 \\
 & $-\mu$ & 0.903 & 0.950 & 0.942 & 0.829 & 0.0174 & 0.0214 & 0.0295 & 0.0213 \\
\addlinespace
2000 & $\mu$ & 0.596 & 0.833 & 0.950 & 0.859 & 0.0345 & 0.0451 & 0.0669 & 0.0250 \\
 & $-\mu$ & 0.928 & 0.946 & 0.941 & 0.828 & 0.0137 & 0.0173 & 0.0248 & 0.0153 \\
\midrule
\addlinespace[0.5em]
\multicolumn{10}{l}{\textit{Regression}}\\
\addlinespace[0.4em]
500 & $\mu$ & 0.831 & 0.906 & 0.939 & 0.923 & 0.1695 & 0.2030 & 0.2696 & 0.1727 \\
 & $-\mu$ & 0.909 & 0.918 & 0.884 & 0.839 & 0.4174 & 0.5074 & 0.6589 & 0.7725 \\
\addlinespace
1000 & $\mu$ & 0.856 & 0.910 & 0.930 & 0.909 & 0.1331 & 0.1636 & 0.2254 & 0.1258 \\
 & $-\mu$ & 0.924 & 0.924 & 0.906 & 0.776 & 0.3378 & 0.4209 & 0.5777 & 0.5180 \\
\addlinespace
2000 & $\mu$ & 0.869 & 0.935 & 0.940 & 0.891 & 0.1048 & 0.1323 & 0.1899 & 0.0913 \\
 & $-\mu$ & 0.935 & 0.932 & 0.925 & 0.671 & 0.2703 & 0.3464 & 0.5002 & 0.3746 \\
\bottomrule
\end{tabular}
\end{table}

Table~\ref{tab:sim_S2} shows the results on $\Sph^2$. For density estimation, the coverage rates of the proposed intervals with $\hCV$ are far below 0.95 at $\mu$, which is explained in the same way as on $\Sph^1$. The smaller bandwidths raise them substantially, whereas the coverage rates of JVK are well below 0.95. For regression, the coverage rates of the proposed intervals are below 0.95, but they get closer to 0.95 as the bandwidth decreases at $\mu$ and as $n$ increases at $-\mu$. The coverage rates of JVK are lower than those of all the proposed intervals at $-\mu$. At $\mu$, they are higher than those of the proposed intervals with $\hCV$ but lower than those with $\hCV \cdot n^{-1/12}$.

On both $\Sph^1$ and $\Sph^2$, the average lengths of the proposed intervals increase as the bandwidth decreases, since $\hat{s}_f(p)$ and $\hat{s}_m(p)$ contain the factor $(nh^d)^{-1/2}$. For density estimation, the JVK intervals are shorter than all the proposed intervals at $\mu$. At $-\mu$, their average lengths lie between those of the proposed intervals with $\hCV$ and with the smallest bandwidth. For regression, the average lengths of JVK are comparable to those of the proposed intervals with $\hCV$ at $\mu$. At $-\mu$, where few observations fall, the JVK intervals are longer than the proposed intervals with the two largest bandwidths.

\FloatBarrier
\subsection{Real-data analysis on \texorpdfstring{$\Sph^1$}{S1}}\label{subsec:flywheels}

We analyze the dataset ``flywheels'' in the R package ``NPCirc'' \citep{Oliveira2014}. It contains $n=60$ observations, each of which consists of the angle of imbalance of a flywheel in radians and the magnitude of the correction in inch-ounces. We take the point on $\Sph^1$ corresponding to the angle as $X$ and the magnitude of the correction as $Y$. We compute the 95\% confidence intervals at the angles $0,\pi/4,\ldots,7\pi/4$.

\begin{figure}[!htb]
\centering
\includegraphics[width=\textwidth]{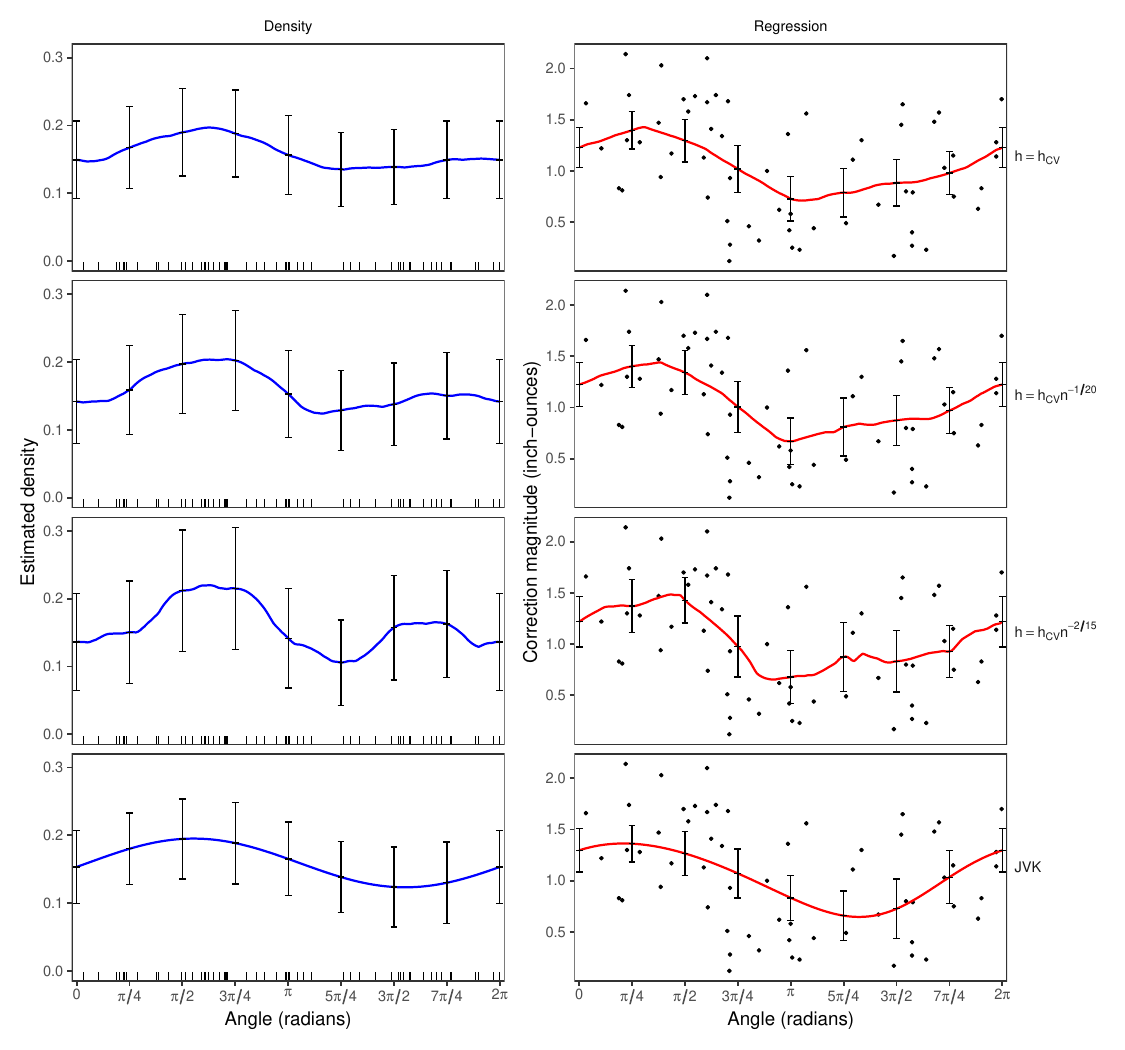}
\caption{Estimated densities (left) and regression functions (right) with the 95\% pointwise confidence intervals for the flywheel data.}
\label{fig:flywheels}
\end{figure}

Figure~\ref{fig:flywheels} shows the estimated densities and regression functions with the 95\% confidence intervals. As the bandwidth decreases, the estimates become less smooth and the confidence intervals tend to become longer. The JVK estimates have relatively simple shapes and smooth
out the local variations shown in the proposed estimates.

\FloatBarrier
\subsection{Real-data analysis on \texorpdfstring{$\Sph^2$}{S2}}\label{subsec:sunspots}

We analyze the dataset ``sunspots\_births'' in the R package ``rotasym''. It contains $n=51{,}303$ groups of newly born sunspots observed from 1872 to 2018. Each observation consists of the mean longitude and latitude of the sunspots in the group and the total area of the group. We take the point on $\Sph^2$ corresponding to the mean longitude and latitude as $X$ and the total area as $Y$. We compute the 95\% confidence intervals on a dense grid of points on $\Sph^2$.

\begin{figure}[!htb]
\centering
\includegraphics[width=\textwidth]{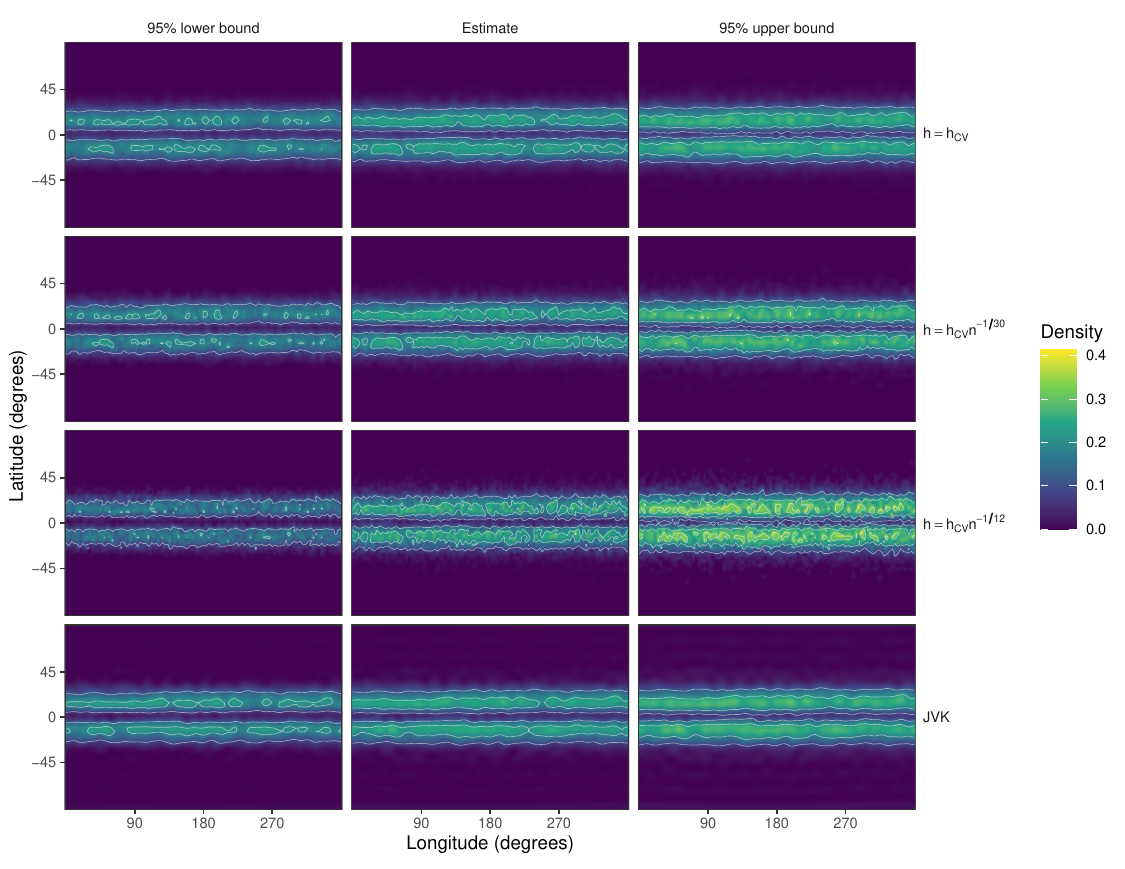}
\caption{Contour plots of the estimated densities (middle) and the 95\% pointwise confidence intervals (left and right) for the sunspot data.}
\label{fig:sunspots_density}
\end{figure}

Figure~\ref{fig:sunspots_density} shows the contour plots of the estimated densities and the 95\% confidence bounds. For each method, the estimated density is concentrated in two bands that are nearly symmetric about the equator. It is high at absolute latitudes below about $25^\circ$ except near the equator, and it is close to zero at higher absolute latitudes. This agrees with the known behavior of sunspots.
At the start of each solar cycle, sunspots appear at
absolute latitudes above about $20^\circ$--$25^\circ$.
As the cycle progresses, the centers of the two bands
drift toward the equator, although sunspots rarely appear
near the equator \citep{Hathaway2015}.
The lower and upper confidence bounds also show the two bands. As the bandwidth decreases, the estimates and the confidence bounds become less smooth. The JVK estimate is similar to the proposed estimate with $\hCV$.

\begin{figure}[!htb]
\centering
\includegraphics[width=\textwidth]{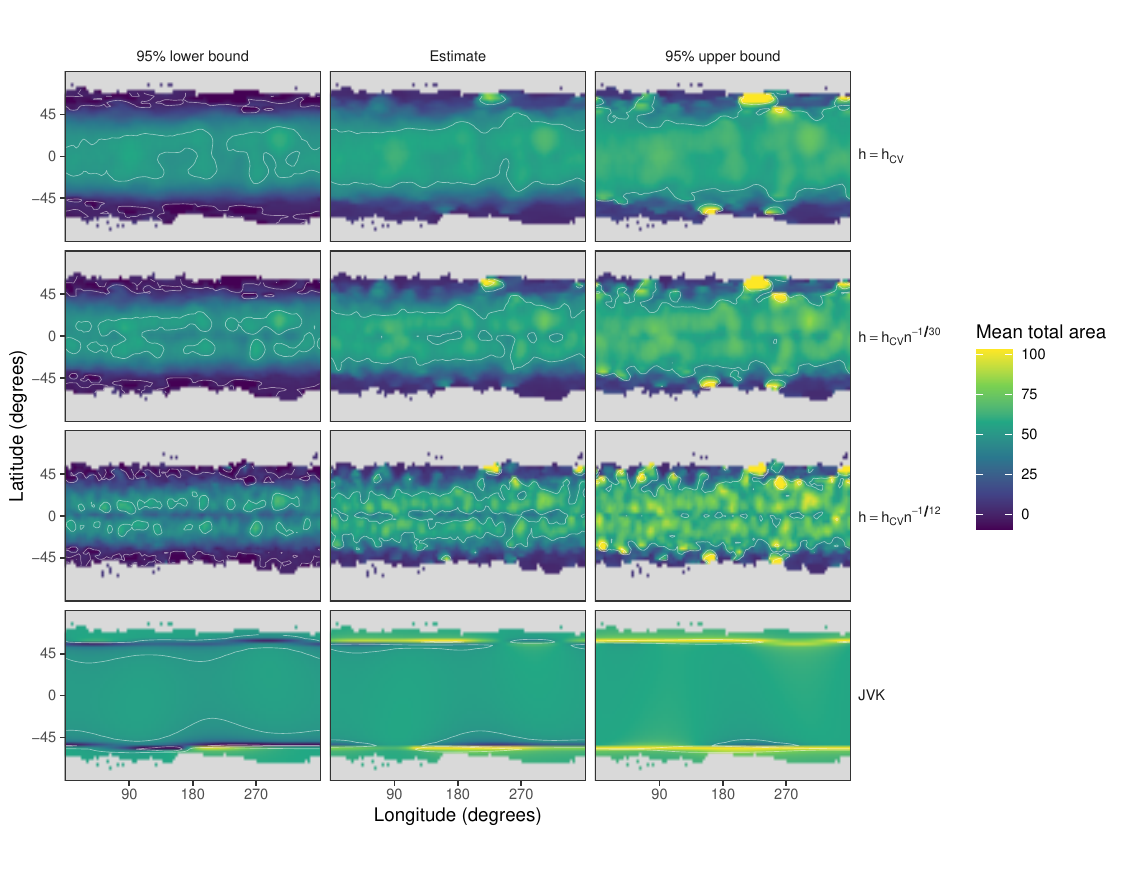}
\caption{Contour plots of the estimated regression functions (middle) and the 95\% pointwise confidence intervals (left and right) for the sunspot data. Gray color indicates the points where $\hat{f}(p)=0$.}
\label{fig:sunspots_regression}
\end{figure}

Figure~\ref{fig:sunspots_regression} shows the contour plots of the estimated regression functions and the 95\% confidence bounds. For the proposed method, the estimated mean total area is large at absolute latitudes below about $25^\circ$, and it decreases as the absolute latitude increases beyond this range. This agrees with the finding of \citet{Takalo2020} that sunspots with large areas occur mainly at absolute latitudes between $10^\circ$ and $25^\circ$. In contrast, the JVK estimate is nearly constant at absolute latitudes below about $45^\circ$, and it changes sharply near latitudes $\pm55^\circ$.

\FloatBarrier
\appendix
\section{Proofs}\label{app:proofs}

As in Section~\ref{sec:prelim}, we identify $T_p\M$ with $\R^d$. We write $\|\cdot\|_\infty$ for the supremum norm. Throughout the Appendix, $C$ denotes a positive constant that does not depend on $n$ or $h$, and its value may change from line to line. In a bound that holds for all points of $\M$, $C$ does not depend on the points either. For a function $g$ of $h$, we write $\dot g(h):=h(dg(h)/dh)$ whenever the derivative $dg(h)/dh$ exists. The identities and bounds involving such derivatives are understood to hold for almost every $h$.

\subsection{Kernel weights and bias expansions}\label{app:lemma}

We first present two lemmas that are used throughout the Appendix.

\begin{lemma}\label{lem:kernel}
Let $p\in\M$ and $r\geq1$, and let $\phi$ be a measurable function on $\M$.
\begin{itemize}
 \item[(a)] If $\phi$ is bounded on a neighborhood of $p$, then for all sufficiently small $h$,
 \[
  \left|\int_\M K_h(p,q)^r\phi(q)\,dV(q)\right|\leq Ch^{-d(r-1)}.
 \]
 \item[(b)] If $\phi$ is continuous at $p$, then
 \[
  \int_\M K_h(p,q)^r\phi(q)\,dV(q)=h^{-d(r-1)}\left(\phi(p)\int_{\R^d}K(\|z\|)^r\,dz+o(1)\right).
 \]
 \item[(c)] If $\phi$ is twice continuously differentiable on a neighborhood of $p$, then
 \[
  \int_\M K_h(p,q)\phi(q)\,dV(q)=\phi(p)+\frac{h^2}{2}\mu_2(K)\Delta\phi(p)+o(h^2).
 \]
\end{itemize}
Moreover, if $\phi$ is continuous on $\M$, then the remainder in (b) is uniform in $p\in\M$. If $\phi$ is twice continuously differentiable on $\M$, then the remainder in (c) is uniform in $p\in\M$.
\end{lemma}

\begin{proof}
 By \eqref{eq:weight} and the same change of variables as in \eqref{eq:cancellation}, we have
\begin{equation}\label{eq:general_identity}
 \int_\M K_h(p,q)^r\phi(q)\,dV(q)=h^{-d(r-1)}\int_{\|z\|\leq1}K(\|z\|)^r\,\phi(\Exp_p(hz))\,\theta_p(\Exp_p(hz))^{1-r}\,dz
\end{equation}
provided that $\phi$ is bounded on $\{q\in\M:\dM(p,q)\leq h\}$.

Since $\sup_{\|z\|\leq1}\dM(p,\Exp_p(hz))\leq h$ by \eqref{eq:distance}, the continuity of $\theta_p$ at $p$ and \eqref{eq:theta_properties} give
\begin{equation}\label{eq:theta_one}
 \sup_{\|z\|\leq1}|\theta_p(\Exp_p(hz))-1|\to0~\text{as }h\to0.
\end{equation}
In particular, $\theta_p(\Exp_p(hz))\geq1/2$ for all sufficiently small $h$ and $\|z\|\leq1$. Hence, (a) follows from \eqref{eq:general_identity} and the boundedness of $K$. If $\phi$ is continuous at $p$, then (b) follows from \eqref{eq:general_identity} since $\phi(\Exp_p(hz))\theta_p(\Exp_p(hz))^{1-r}\to\phi(p)$ uniformly over $\|z\|\leq1$. For (c), recall that $\psi_p(z)=\phi(\Exp_p(z))$. By Taylor's theorem, it holds that
\begin{equation}\label{eq:taylor}
 \psi_p(hz)=\psi_p(0)+h\,z^\top\nabla\psi_p(0)+\frac{h^2}{2}\,z^\top D^2\psi_p(0)\,z+o(h^2)
\end{equation}
uniformly over $\|z\|\leq1$. By symmetry, we have
\[
 \int_{\R^d}zK(\|z\|)\,dz=0,\quad
 \int_{\R^d}zz^\top K(\|z\|)\,dz=\mu_2(K)I_d,
\]
where $I_d$ denotes the $d\times d$ identity matrix. Thus, substituting \eqref{eq:taylor} into \eqref{eq:cancellation} and using \eqref{eq:normal_derivatives}, we get (c).

It remains to prove the uniform versions. Note that $\theta_p(q)$ is continuous on the compact set $\{(p,q)\in\M\times\M:\dM(p,q)\leq\iM/2\}$, so that it is uniformly continuous on this set. Hence, \eqref{eq:theta_one} holds uniformly in $p$. This and the uniform continuity of $\phi$ give the uniform version of (b). For (c), the second derivatives of $\phi(\Exp_p(z))$ with respect to $z$ are continuous on the compact set $\{(p,z):p\in\M,\,z\in T_p\M,\,\|z\|_p\leq\iM\}$. Hence, the remainder in \eqref{eq:taylor} is uniform in $p$.
\end{proof}

For $p\in\M$ and $0<h<\iM$, define
\[
 f_h(p):=\E(K_h(p,X)),\quad
 m_h(p):=\frac{\E(K_h(p,X)Y)}{f_h(p)},\quad
 b_h(p):=\E\bigl(K_h(p,X)(Y-m(p))\bigr).
\]
Note that $f_h(p)-f(p)$ and $m_h(p)-m(p)$ are the left-hand sides of \eqref{eq:density_bias} and \eqref{eq:reg_bias}, respectively, and that $b_h(p)=f_h(p)(m_h(p)-m(p))$.

\begin{lemma}\label{lem:bias}\leavevmode
\begin{itemize}
 \item[(a)] Under Assumption~\ref{ass:density}, it holds that $f_h(p)-f(p)=h^2B_f(p)+o(h^2)$. If $f$ is twice continuously differentiable on $\M$, then the remainder $o(h^2)$ is uniform in $p\in\M$, and $\sup_{p\in\M}|f_h(p)-f(p)|\leq Ch^2$ for $0<h<\iM$.
 \item[(b)] Under Assumption~\ref{ass:regression}, it holds that $m_h(p)-m(p)=h^2B_m(p)+o(h^2)$. If $f$ is continuously differentiable and positive on $\M$ and $m$ is twice continuously differentiable on $\M$, then the remainder $o(h^2)$ is uniform in $p\in\M$, and $\sup_{p\in\M}|m_h(p)-m(p)|\leq Ch^2$ for $0<h<\iM$.
\end{itemize}
\end{lemma}

\begin{proof}

For (a), the expansion and its uniform version follow from Lemma~\ref{lem:kernel}(c) with $\phi=f$. For (b), let $\psi_m(z):=m(\Exp_p(z))$ and $\psi_f(z):=f(\Exp_p(z))$. By \eqref{eq:cancellation}, we have
\[
 b_h(p)
 =\int_{\|z\|\leq1}K(\|z\|)\bigl(\psi_m(hz)-\psi_m(0)\bigr)\psi_f(hz)\,dz.
\]
Applying \eqref{eq:taylor} to $\psi_m$ and writing $\psi_f(hz)=f(p)+h\,z^\top\nabla\psi_f(0)+o(h)$ uniformly over $\|z\|\leq1$, we get
\[
 \begin{aligned}
 b_h(p)&=h^2\mu_2(K)\left(\frac{f(p)}{2}\Delta m(p)+\langle\nabla m(p),\nabla f(p)\rangle_p\right)+o(h^2)\\
       &=h^2f(p)B_m(p)+o(h^2)
 \end{aligned}
\]
as in the proof of Lemma~\ref{lem:kernel}(c). Since $m_h(p)-m(p)=b_h(p)/f_h(p)$ and $f_h(p)\to f(p)>0$ by Lemma~\ref{lem:kernel}(b), we get the desired expansion. Now, suppose that $f$ is continuously differentiable and positive on $\M$ and $m$ is twice continuously differentiable on $\M$. Then, the remainders in the above expansions are uniform in $p\in\M$ as in the proof of Lemma~\ref{lem:kernel}. Also, we have $f_h(p)\geq\min_{q\in\M}f(q)>0$ by \eqref{eq:cancellation} and $\sup_{p\in\M}|f_h(p)-f(p)|\to0$ by Lemma~\ref{lem:kernel}(b). Hence, the expansion of $m_h(p)-m(p)$ is uniform in $p\in\M$.

It remains to prove the bounds in (a) and (b). By the uniform expansions, there exists $h_0>0$ such that the bounds hold for $0<h\leq h_0$. For $h_0<h<\iM$, they follow from $|f_h(p)-f(p)|\leq2\|f\|_\infty$ and $|m_h(p)-m(p)|\leq2\|m\|_\infty$.
\end{proof}

\subsection{Proofs for Section~\ref{sec:density}}\label{app:density}

\subsubsection{Proof of Theorem~\ref{thm:density}}

Since $\E(\hat{f}(p))=f_h(p)$, \eqref{eq:density_bias} follows from Lemma~\ref{lem:bias}(a). To prove \eqref{eq:density_clt_smoothed}, we write
\[
 \sqrt{nh^d}\bigl(\hat{f}(p)-f_h(p)\bigr)=\sum_{i=1}^n\xi_i,\quad \xi_i:=\left(\frac{h^d}{n}\right)^{1/2}\bigl(K_h(p,X_i)-f_h(p)\bigr).
\]
Here, $\xi_1,\ldots,\xi_n$ are i.i.d.\ with mean zero. By \eqref{eq:density_bias} and Lemma~\ref{lem:kernel}(b) with $r=2$ and $\phi=f$, we have
\[
 \sum_{i=1}^n\Var(\xi_i)=h^d\bigl(\E(K_h(p,X)^2)-f_h(p)^2\bigr)\to f(p)R(K)>0.
\]
By \eqref{eq:weight} and \eqref{eq:theta_one}, $\max_{1\leq i\leq n}|\xi_i|\leq C(nh^d)^{-1/2}\to0$, so that the Lindeberg condition holds. Hence, the Lindeberg--Feller central limit theorem gives \eqref{eq:density_clt_smoothed}. If $nh^{d+4}\to0$, then $\sqrt{nh^d}\,(f_h(p)-f(p))\to0$ by \eqref{eq:density_bias}. Thus, \eqref{eq:density_clt_true} follows from \eqref{eq:density_clt_smoothed} and Slutsky's theorem.

\subsubsection{Proof of Theorem~\ref{cor:density_ci}}

By \eqref{eq:density_clt_true} and $nh^d\to\infty$, we have $\hat{f}(p)\pto f(p)$, so that $\sqrt{nh^d}\,\hat{s}_f(p)\pto(f(p)R(K))^{1/2}>0$. By \eqref{eq:density_clt_true} and Slutsky's theorem, we get
\[
 \Prob(f(p)\in\CI_f(p))=\Prob\Bigl(\sqrt{nh^d}\,|\hat{f}(p)-f(p)|\leq z_{1-\alpha/2}\sqrt{nh^d}\,\hat{s}_f(p)\Bigr)\to1-\alpha.
\]

\subsection{Proofs for Section~\ref{app:cv}}\label{app:cv_proof}

We first introduce the notation and the lemmas that are used in both this subsection and Appendix~\ref{app:cv_reg_proof}. In these two subsections, $\mathcal H_n=[a_n,b]$ is the interval in Assumption~\ref{ass:cv}(c) or in Assumption~\ref{ass:cv_reg}(d). We take sufficiently large $n$ such that $na_n^d\geq1$ and $n\geq2L$. Then, $a_n\geq n^{-1/d}$, $n_\ell\geq n/(2L)$ and $m_\ell\geq n/4$. Define
\[
 \bar m:=n(1-1/L),\quad \Lambda_n(h):=h^4+\frac{1}{nh^d},\quad \rho:=\frac{d}{2(d+4)}.
\]
Note that $|m_\ell-\bar m|<1$ since $|n_\ell-n/L|<1$. By considering $h\geq n^{-1/(d+4)}$ and $h<n^{-1/(d+4)}$ separately, we get $\Lambda_n(h)\geq n^{-4/(d+4)}=n^{2\rho-1}$ for all $h>0$. Thus,
\begin{equation}\label{eq:rates}
 \frac{\Lambda_n(h)}{n}\leq n^{-2\rho}\Lambda_n(h)^2,\quad
 \frac{1}{n^3h^{2d}}\leq\frac{\Lambda_n(h)^2}{n}.
\end{equation}

We also need the derivative of $K_h$ with respect to $h$. Under Assumption~\ref{ass:cv}(b), $K$ is Lipschitz continuous, so that it is differentiable almost everywhere. Define
\[
 \tilde K(t):=-d\cdot K(t)-t\cdot\frac{dK(t)}{dt},\quad t\geq0,
\]
where we set $dK(t)/dt:=0$ if $K$ is not differentiable at $t$. Also, define $\tilde K_h$ as in \eqref{eq:weight} with $K$ replaced by $\tilde K$. Since $\tilde K$ is bounded and vanishes on $(1,\infty)$, \eqref{eq:cancellation} holds with $\tilde K$ in place of $K$.

The following three lemmas are used in the proofs of Theorems~\ref{thm:cv} and~\ref{thm:cv_reg}. The first lemma collects the properties of $K_h$ and $\tilde K_h$.

\begin{lemma}\label{lem:weight}
Under Assumption~\ref{ass:cv}(b), the following hold for $q,y\in\M$.
\begin{itemize}
 \item[(a)] For $0<h\leq b$,
 \begin{equation}\label{eq:cv_kernel}
  K_h(q,y)\leq\frac{C}{h^d}.
 \end{equation}
 \item[(b)] For $0<a<b$, $K_h(q,y)$ is Lipschitz continuous in $h\in[a,b]$, and
 \begin{equation}\label{eq:cv_derivative}
  \dot K_h(q,y)=\tilde K_h(q,y)~\text{for almost every }h\in(0,b].
 \end{equation}
 Also, $|\tilde K_h(q,y)|\leq Ch^{-d}$ for $0<h\leq b$ and $\int_{\R^d}\tilde K(\|z\|)\,dz=0$.
 \item[(c)] For $0<a\leq b$ and $a\leq h,h'\leq b$,
 \begin{equation}\label{eq:cv_lipschitz}
  |K_h(q,y)-K_{h'}(q,y)|\leq Ca^{-d-1}|h-h'|,
 \end{equation}
 where $C$ does not depend on $a$.
 \item[(d)] $V(\{y\in\M:\dM(q,y)\leq t\})\leq Ct^d$ for $0<t\leq b$.
\end{itemize}
\end{lemma}

\begin{proof}
(a) Note that $\theta_q(y)$ is continuous and positive on the compact set $\{(q,y)\in\M\times\M:\dM(q,y)\leq b\}$, so that it is bounded away from zero and infinity on this set. Since $K$ is bounded, we have $K_h(q,y)\leq Ch^{-d}$.

(b) Since $K$ is Lipschitz continuous on $[0,\infty)$ and vanishes on $(1,\infty)$, $K_h(q,y)$ is Lipschitz continuous in $h\in[a,b]$, and its derivative with respect to $h$ equals $h^{-1}\tilde K_h(q,y)$ for almost every $h$. This gives \eqref{eq:cv_derivative}. The bound for $\tilde K_h$ follows as in (a) since $\tilde K$ is bounded. Differentiating $\int_\M K_h(q,y)\,dV(y)=1$ with respect to $h$ and using \eqref{eq:cancellation} with $\tilde K$ in place of $K$, we also get $\int_{\R^d}\tilde K(\|z\|)\,dz=0$.

(c) Since $K_h(q,y)$ is Lipschitz continuous in $h\in[a,b]$, \eqref{eq:cv_derivative} and the bound for $\tilde K_h$ in (b) give \eqref{eq:cv_lipschitz}.

(d) This follows from \eqref{eq:volume_density} since $\theta_q(y)$ is bounded for $\dM(q,y)\leq b$.
\end{proof}

\begin{lemma}\label{lem:grid}
Let $S_n$ be a random function on $\mathcal H_n$ whose realizations are absolutely continuous on $\mathcal H_n$. Suppose that
\[
 \E(S_n(h)^2)\leq Cn^{-2\tau}\Lambda_n(h)^2,\quad
 \E(\dot S_n(h)^2)\leq Cn^{-2\tau}\Lambda_n(h)^2
\]
for some $\tau>0$ and all sufficiently large $n$, where the first bound holds for all $h\in\mathcal H_n$ and the second bound holds for almost every $h\in\mathcal H_n$. Then, $\sup_{h\in\mathcal H_n}|S_n(h)|/\Lambda_n(h)\pto0$.
\end{lemma}

\begin{proof}

Let $U_n(h):=S_n(h)/\Lambda_n(h)$. By the assumptions and the Cauchy--Schwarz inequality, $\E(|U_n(h)|)\leq Cn^{-\tau}$ for $h\in\mathcal H_n$. Since $|\dot\Lambda_n(h)|\leq\max(4,d)\Lambda_n(h)$, the same bound holds for $\E(|\dot U_n(h)|)$ for almost every $h\in\mathcal H_n$. Hence, by the absolute continuity of $U_n$ and Fubini's theorem, we have
\[
 \E\Bigl(\sup_{h\in\mathcal H_n}|U_n(h)|\Bigr)
 \leq\E(|U_n(a_n)|)+\int_{a_n}^b\E(|\dot U_n(h)|)\,\frac{dh}{h}
 \leq Cn^{-\tau}(1+\log(b/a_n)),
\]
which tends to zero since $a_n\geq n^{-1/d}$. This proves the lemma.
\end{proof}

Let $Z:=(X,Y)$ and $Z_i:=(X_i,Y_i)$ for $1\leq i\leq n$, where we set $Y\equiv0$ and $Y_i\equiv0$ in the setting of Section~\ref{app:cv}. Fix $1\leq\ell\leq L$ and $h\in\mathcal H_n$. For $k=1,2$, define
\[
 \hat N_k(q):=c_k(q)+\frac{1}{m_\ell}\sum_{j\notin I_\ell}\varphi_k(q,Z_j),\quad q\in\M,
\]
where $c_k$ is a deterministic function on $\M$ and $\varphi_k$ is a deterministic function on $\M\times(\M\times\R)$. Also, let $\hat Q:=\int_\M\hat N_1(q)\hat N_2(q)w(q)\,dV(q)$ for a deterministic function $w$ on $\M$, and let $\kappa_h(q,x):=h^{-d}\one(\dM(q,x)\leq h)+1$ for $q,x\in\M$.

\begin{lemma}\label{lem:quadratic}
Suppose that $f$ is bounded and $\sup_{q\in\M}\E(Y^4|X=q)<\infty$. Suppose also that
\[
 \E(\varphi_k(q,Z))=0,\quad|c_k(q)|\leq Ch^2,\quad|\varphi_k(q,z)|\leq C(1+|y|)\kappa_h(q,x),\quad|w(q)|\leq C
\]
for $k=1,2$, $q\in\M$ and $z=(x,y)\in\M\times\R$. Then,
\[
 \E(\hat N_k(q)^4)\leq C\Lambda_n(h)^2,\quad
 \Var(\hat Q)\leq Cn^{-2\rho}\Lambda_n(h)^2
 \]
for $q\in\M$ and $k=1,2$.
\end{lemma}

\begin{proof}

By Lemma~\ref{lem:weight}(d) and the boundedness of $f$, we have
\begin{equation}\label{eq:a_bounds}
 \int_\M \kappa_h(q,x)^t\,dV(q)\leq Ch^{-d(t-1)},\quad \E(\kappa_h(q,X)^t)\leq Ch^{-d(t-1)},\quad t=1,2,4.
\end{equation}
Hence, $\E(\varphi_k(q,Z)^t)\leq Ch^{-d(t-1)}$ for $t=2,4$ by the condition on $\E(Y^4|X)$. Expanding the fourth power and using independence and $\E(\varphi_k(q,Z))=0$, we get
\[
 \E\bigl((\hat N_k(q)-c_k(q))^4\bigr)
 \leq\frac{\E(\varphi_k(q,Z)^4)}{m_\ell^3}
 +\frac{3(\E(\varphi_k(q,Z)^2))^2}{m_\ell^2}
 \leq C(nh^d)^{-2}
\]
since $m_\ell\geq n/4$ and $nh^d\geq1$. This and $|c_k(q)|\leq Ch^2$ give the first assertion.

For $j\notin I_\ell$, write $\varphi_{kj}:=\varphi_k(\cdot,Z_j)$ and $\hat N_k^{(-j)}:=\hat N_k-\varphi_{kj}/m_\ell$. Denote by $\hat Q^{(-j)}$ the integral defining $\hat Q$ with $\hat N_k$ replaced by $\hat N_k^{(-j)}$ for $k=1,2$. Then,
\begin{align*}
 \hat Q-\hat Q^{(-j)}&=\frac1{m_\ell}\int_\M\bigl(\varphi_{1j}(q)\hat N_2^{(-j)}(q)+\varphi_{2j}(q)\hat N_1^{(-j)}(q)\bigr)w(q)\,dV(q)\\
 &\quad+\frac1{m_\ell^2}\int_\M\varphi_{1j}(q)\varphi_{2j}(q)w(q)\,dV(q).
\end{align*}%
By the same argument as above, $\E(\hat N_k^{(-j)}(q)^2)\leq C\Lambda_n(h)$. Since $\hat N_k^{(-j)}$ is independent of $Z_j$, the Cauchy--Schwarz inequality and \eqref{eq:a_bounds} give
\[
 \begin{aligned}
 \E\left(\left(\int_\M\varphi_{1j}(q)\hat N_2^{(-j)}(q)w(q)\,dV(q)\right)^2\Bigm|Z_j\right)
 &\leq C\Lambda_n(h)\left(\int_\M|\varphi_{1j}(q)|\,dV(q)\right)^2\\
 &\leq C\Lambda_n(h)(1+|Y_j|)^2.
 \end{aligned}
\]
The same bound holds with $\varphi_{2j}(q)\hat N_1^{(-j)}(q)$ in place of $\varphi_{1j}(q)\hat N_2^{(-j)}(q)$. By \eqref{eq:a_bounds}, 
\[
\left|\int_\M\varphi_{1j}(q)\varphi_{2j}(q)w(q)\,dV(q)\right|\leq Ch^{-d}(1+|Y_j|)^2.
\]
Hence, by the Efron--Stein inequality \citep[Theorem~3.1]{BoucheronLugosiMassart2013} and $\E(Y^4)\leq C$, we get
\[
 \Var(\hat Q)\leq\sum_{j\notin I_\ell}\E((\hat Q-\hat Q^{(-j)})^2)
 \leq C\left(\frac{\Lambda_n(h)}n+\frac1{n^3h^{2d}}\right)\leq Cn^{-2\rho}\Lambda_n(h)^2,
\]
where the last inequality follows from \eqref{eq:rates}.
\end{proof}

We now turn to Theorem~\ref{thm:cv}. Define
\[
 \beta_h(q):=f_h(q)-f(q),\quad A_f:=\int_\M B_f(q)^2\,dV(q),\quad v_f(h):=\int_\M\Var(K_h(q,X))\,dV(q).
\]
Note that $\beta_h(q)$ is the bias of $\hat f_{-\ell}(q)$ and $v_f(h)/m_\ell$ is the integrated variance of $\hat f_{-\ell}$.

\begin{lemma}\label{lem:cv_bias}
Under Assumptions~\ref{ass:cv}(a) and \ref{ass:cv}(b), the following hold.
\begin{itemize}
 \item[(a)] For $q\in\M$ and $0<h\leq b$,
 \begin{equation}\label{eq:beta_derivative}
  |\beta_h(q)|+|\dot\beta_h(q)|\leq Ch^2.
 \end{equation}
 \item[(b)] $A_f>0$ and $\int_\M\beta_h(q)^2\,dV(q)=A_fh^4+o(h^4)$ as $h\to0$. Moreover, there exists $c>0$ such that $\int_\M\beta_h(q)^2\,dV(q)\geq ch^4$ for $0<h\leq b$.
 \item[(c)] $h^dv_f(h)\to R(K)$ as $h\to0$.
\end{itemize}
\end{lemma}

\begin{proof}

(a) The bound for $\beta_h(q)$ follows from Lemma~\ref{lem:bias}(a). By \eqref{eq:cv_derivative}, \eqref{eq:cv_lipschitz} and the dominated convergence theorem, we have $\dot f_h(q)=\E(\tilde K_h(q,X))$. Hence, \eqref{eq:cancellation} with $\tilde K$ in place of $K$ gives
\[
 \dot\beta_h(q)=\dot f_h(q)=\int_{\|z\|\leq1}\tilde K(\|z\|)\,\psi_f(hz)\,dz,
\]
where $\psi_f(z)=f(\Exp_q(z))$. Note that $\int_{\R^d}\tilde K(\|z\|)\,dz=0$ by Lemma~\ref{lem:weight}(b) and $\int_{\R^d}z\tilde K(\|z\|)\,dz=0$ by symmetry. Hence, the last integral does not change if we replace $\psi_f(hz)$ by $\psi_f(hz)-\psi_f(0)-h\,z^\top\nabla\psi_f(0)$. By Taylor's theorem, the latter is bounded in absolute value by $Ch^2$ for $q\in\M$ and $\|z\|\leq1$, where the uniformity in $q$ follows as in the proof of Lemma~\ref{lem:kernel}. This gives the bound for $\dot\beta_h(q)$.

(b) By the uniform version of Lemma~\ref{lem:bias}(a), we have $\beta_h(q)=h^2B_f(q)+o(h^2)$ uniformly in $q\in\M$. This gives the expansion. By Green's identity \citep[Chapter~I, Equation~(36)]{Chavel1984}, it holds that $\int_\M f(q)\Delta f(q)\,dV(q)=-\int_\M\|\nabla f(q)\|_q^2\,dV(q)$, which is not zero since $\M$ is connected and $f$ is not constant. Hence, $\Delta f$ is not identically zero, so that $A_f>0$. This and the expansion give the lower bound for all sufficiently small $h$. Since $\int_\M\beta_h(q)^2\,dV(q)$ is continuous in $h\in(0,b]$ by \eqref{eq:cancellation} and the dominated convergence theorem, it suffices to show that it is positive for each $h\in(0,b]$. Since $\beta_h(q)=\int_\M K_h(q,y)(f(y)-f(q))\,dV(y)$ by \eqref{eq:cancellation}, the symmetry of $K_h$ gives
\begin{equation}\label{eq:symmetry}
 \int_\M\int_\M K_h(q,y)(f(y)-f(q))^2\,dV(y)\,dV(q)=-2\int_\M f(q)\beta_h(q)\,dV(q).
\end{equation}
If $\int_\M\beta_h(q)^2\,dV(q)=0$ for some $h$, then the right-hand side is zero. Since $K$ is positive near zero by Assumption~\ref{ass:cv}(b), this implies that $f$ is locally constant, which contradicts the assumption on $f$ since $\M$ is connected.

(c) By Lemma~\ref{lem:kernel}(b) with $r=2$ and $\phi=f$, $h^d\E(K_h(q,X)^2)$ converges to $R(K)f(q)$ uniformly in $q\in\M$. Since $f_h(q)\leq\|f\|_\infty$ by \eqref{eq:cancellation} and $\int_\M f(q)\,dV(q)=1$, the assertion follows.
\end{proof}

\subsubsection{Proof of Theorem~\ref{thm:cv}}

\emph{Step 1.} Define
\[
 \Phi_{f,n}(h):=\int_\M\beta_h(q)^2\,dV(q)+\sum_{\ell=1}^L\frac{n_\ell}{n}\frac{v_f(h)}{m_\ell},\quad
 \Xi_{f,n}:=\int_\M f(q)^2\,dV(q)-\frac2n\sum_{i=1}^nf(X_i),
\]
and $R_{f,n}(h):=\mathrm{CV}(h)-\Phi_{f,n}(h)-\Xi_{f,n}$. Note that $\Xi_{f,n}$ does not depend on $h$. In this step, we show that
\begin{equation}\label{eq:cv_uniform}
 \sup_{h\in\mathcal H_n}\frac{|R_{f,n}(h)|}{\Lambda_n(h)}\pto0.
\end{equation}
By \eqref{eq:cv_lipschitz}, $R_{f,n}$ is Lipschitz continuous on $\mathcal H_n$, and hence absolutely continuous on $\mathcal H_n$. Thus, by Lemma~\ref{lem:grid} with $S_n=R_{f,n}$ and $\tau=\rho$, it suffices to show that $\E(R_{f,n}(h)^2)$ and $\E(\dot R_{f,n}(h)^2)$ are bounded by $Cn^{-2\rho}\Lambda_n(h)^2$.

For each $\ell$, let $g_\ell(q):=\hat{f}_{-\ell}(q)-f(q)$, $Q_{f,\ell}(h):=\int_\M g_\ell(q)^2\,dV(q)$ and
\[
 \Gamma_\ell(h):=\frac{1}{n_\ell}\sum_{i\in I_\ell}g_\ell(X_i)-\int_\M g_\ell(q)f(q)\,dV(q).
\]
Since $\E(Q_{f,\ell}(h))=\int_\M\beta_h(q)^2\,dV(q)+v_f(h)/m_\ell$, substituting $\hat{f}_{-\ell}=f+g_\ell$ into $\mathrm{CV}(h)$ gives
\[
 R_{f,n}(h)=\sum_{\ell=1}^L\frac{n_\ell}{n}\bigl(Q_{f,\ell}(h)-\E(Q_{f,\ell}(h))-2\Gamma_\ell(h)\bigr).
\]

Note that
\[
 \begin{aligned}
 g_\ell(q)&=\beta_h(q)+\frac{1}{m_\ell}\sum_{j\notin I_\ell}\xi_h(q,X_j),\\
 \dot g_\ell(q)&=\dot\beta_h(q)+\frac{1}{m_\ell}\sum_{j\notin I_\ell}\dot\xi_h(q,X_j),
 \end{aligned}
\]
where $\xi_h(q,y):=K_h(q,y)-f_h(q)$ and $\dot\xi_h(q,y)=\tilde K_h(q,y)-\dot f_h(q)$. By Lemmas~\ref{lem:weight}(a) and \ref{lem:weight}(b) and \eqref{eq:beta_derivative}, both $g_\ell$ and $\dot g_\ell$ satisfy the conditions on $\hat N_k$ in Lemma~\ref{lem:quadratic} with $Y\equiv0$. Since $\dot Q_{f,\ell}(h)=2\int_\M g_\ell(q)\dot g_\ell(q)\,dV(q)$, the lemma gives
\[
 \Var(Q_{f,\ell}(h))+\Var(\dot Q_{f,\ell}(h))\leq Cn^{-2\rho}\Lambda_n(h)^2.
\]
Here, by \eqref{eq:cv_lipschitz}, the moment bounds and Fubini's theorem, we may differentiate under the integral and expectation signs.

Next, given $(X_j)_{j\notin I_\ell}$, each of $\Gamma_\ell(h)$ and $\dot\Gamma_\ell(h)$ is an average of $n_\ell$ independent random variables with mean zero. By Lemma~\ref{lem:quadratic} and \eqref{eq:rates}, we have
\[
 \begin{aligned}
 \E(\Gamma_\ell(h)^2)+\E(\dot\Gamma_\ell(h)^2)
 &\leq\frac{1}{n_\ell}\int_\M\E\bigl(g_\ell(q)^2+\dot g_\ell(q)^2\bigr)f(q)\,dV(q)\\
 &\leq\frac{C\Lambda_n(h)}{n}\leq Cn^{-2\rho}\Lambda_n(h)^2.
 \end{aligned}
\]
Since $L$ is fixed, the above two bounds give the desired bounds for $R_{f,n}$ and prove \eqref{eq:cv_uniform}.

\emph{Step 2.} Define
\[
 \Psi_n(h):=A_fh^4+\frac{R(K)}{\bar mh^d},\quad h_n^*:=\left(\frac{d\cdot R(K)}{4A_f\bar m}\right)^{1/(d+4)}.
\]
Lemma~\ref{lem:cv_bias}(b) gives $\int_\M\beta_h(q)^2\,dV(q)\geq ch^4$ for $h\in\mathcal H_n$. By Lemma~\ref{lem:cv_bias}(c), there exists $h_1\in(0,b]$ such that $v_f(h)/m_\ell\geq R(K)/(2nh^d)$ for $h\leq h_1$. For $h>h_1$, we have $(nh^d)^{-1}\leq h^4$ for large $n$. Combining these, we get $\Phi_{f,n}(h)\geq c_1\Lambda_n(h)$ for $h\in\mathcal H_n$ and large $n$, where $c_1:=\min(c,R(K))/2$. This and \eqref{eq:cv_uniform} give
\begin{equation}\label{eq:cv_ratio}
 \mathrm{CV}(h)-\Xi_{f,n}=\Phi_{f,n}(h)(1+o_p(1))~\text{uniformly over }h\in\mathcal H_n.
\end{equation}

Since $h_n^*$ is of order $n^{-1/(d+4)}$, we have $h_n^*\in\mathcal H_n$ for all sufficiently large $n$, so that $\mathrm{CV}(\hCV)\leq\mathrm{CV}(h_n^*)$. Hence, \eqref{eq:cv_ratio} gives
\begin{equation}\label{eq:cv_basic}
 \Phi_{f,n}(\hCV)\leq\Phi_{f,n}(h_n^*)(1+o_p(1)).
\end{equation}
By Lemma~\ref{lem:cv_bias} and $|m_\ell-\bar m|<1$, it holds that $\Phi_{f,n}(h)/\Psi_n(h)\to1$ as $n\to\infty$ and $h\to0$. In particular, $\Phi_{f,n}(h_n^*)=O(n^{-4/(d+4)})$, so that \eqref{eq:cv_basic} and $\Phi_{f,n}(\hCV)\geq c_1\hCV^4$ give $\hCV\pto0$. Thus, \eqref{eq:cv_basic} also holds with $\Phi_{f,n}$ replaced by $\Psi_n$. Note that
\[
 \frac{\Psi_n(th_n^*)}{\Psi_n(h_n^*)}
 =\frac{dt^4+4t^{-d}}{d+4},\quad t>0.
\]
The right-hand side is continuous in $t$, has its unique
minimum $1$ at $t=1$ and tends to infinity as $t\to0$
or $t\to\infty$. Hence, we get $\hCV/h_n^*\pto1$. Substituting $\bar m=n(1-1/L)$ into the expression for $h_n^*$ gives the desired result.

\subsection{Proofs for Section~\ref{sec:regression}}\label{app:regression}

Let $U$ be the neighborhood in Assumption~\ref{ass:regression}. We take sufficiently small $h$ such that $K_h(p,q)=0$ for $q\notin U$. Since $|y|^t\leq1+|y|^{2+\eta}$ for $0\leq t\leq2+\eta$, we have
\begin{equation}\label{eq:moment_bound}
 \sup_{q\in U}\E(|Y|^t| X=q)\leq C,\quad 0\leq t\leq2+\eta.
\end{equation}

\subsubsection{Proof of Theorem~\ref{thm:regression}}

Lemma~\ref{lem:bias}(b) gives \eqref{eq:reg_bias}. Let $\zeta_i:=(h^d/n)^{1/2}K_h(p,X_i)(Y_i-m_h(p))$. Then, $\zeta_1,\ldots,\zeta_n$ are i.i.d.\ with mean zero. On $\{\hat{f}(p)>0\}$, we have
\begin{equation}\label{eq:reg_ratio}
 \sqrt{nh^d}(\hat{m}(p)-m_h(p))=\frac{1}{\hat{f}(p)}\sum_{i=1}^n\zeta_i.
\end{equation}
Since $m$ is continuous at $p$ and $m_h(p)\to m(p)$ by \eqref{eq:reg_bias}, we have $\sup_{\dM(p,q)\leq h}|m(q)-m_h(p)|\to0$. Hence, applying Lemma~\ref{lem:kernel}(a) with $r=2$ to $f$ and Lemma~\ref{lem:kernel}(b) with $r=2$ to $\sigma^2f$, we get
\[
 \begin{aligned}
 \sum_{i=1}^n\Var(\zeta_i)
 &=h^d\int_\M K_h(p,q)^2\bigl(\sigma^2(q)+(m(q)-m_h(p))^2\bigr)f(q)\,dV(q)\\
 &\to\sigma^2(p)f(p)R(K).
 \end{aligned}
\]
By \eqref{eq:moment_bound}, the boundedness of $m_h(p)$ and Lemma~\ref{lem:kernel}(a) with $r=2+\eta$, we also have
\[
 \sum_{i=1}^n\E(|\zeta_i|^{2+\eta})\leq Cn\left(\frac{h^d}{n}\right)^{1+\eta/2}\int_\M K_h(p,q)^{2+\eta}f(q)\,dV(q)\leq C(nh^d)^{-\eta/2}\to0.
\]
Thus, the Lyapunov central limit theorem gives $\sum_{i=1}^n\zeta_i\dto N(0,\sigma^2(p)f(p)R(K))$. By Lemmas~\ref{lem:kernel}(a) and \ref{lem:kernel}(b), $\Var(\hat f(p))\leq n^{-1}\E(K_h(p,X)^2)\leq C(nh^d)^{-1}\to0$ and $f_h(p)\to f(p)$. Hence, $\hat f(p)\pto f(p)>0$, so that \eqref{eq:reg_clt_smoothed} follows from \eqref{eq:reg_ratio} and Slutsky's theorem. Finally, \eqref{eq:reg_clt_true} follows from \eqref{eq:reg_bias} and \eqref{eq:reg_clt_smoothed} as in the proof of Theorem~\ref{thm:density}.

\subsubsection{Proof of Theorem~\ref{cor:reg_ci}}

Let $\hat S_2:=n^{-1}\sum_{i=1}^nK_h(p,X_i)Y_i^2$. On $\{\hat f(p)>0\}$, we have $\hat\sigma^2(p)=\hat S_2/\hat f(p)-\hat m(p)^2$. By Theorem~\ref{thm:regression} and its proof, $\hat m(p)\pto m(p)$ and $\hat f(p)\pto f(p)>0$. Thus, to prove the first assertion, it suffices to show that $\hat S_2\pto(\sigma^2(p)+m(p)^2)f(p)$. Since $\E(Y^2|X=q)=\sigma^2(q)+m(q)^2$ is continuous at $p$, Lemma~\ref{lem:kernel}(b) gives $\E(\hat{S}_2)\to(\sigma^2(p)+m(p)^2)f(p)$. Let $t:=1+\min(\eta/2,1)$. Then, $1<t\leq2$ and $2t\leq2+\eta$, so that the inequality of \citet{vonBahrEsseen1965}, \eqref{eq:moment_bound} and Lemma~\ref{lem:kernel}(a) give
\[
 \E(|\hat{S}_2-\E(\hat{S}_2)|^t)\leq Cn^{1-t}\E(K_h(p,X)^t|Y|^{2t})\leq C(nh^d)^{1-t}\to0.
\]
This proves the first assertion. 

Since $\sqrt{nh^d}\,\hat s_m(p)\pto(\sigma^2(p)R(K)/f(p))^{1/2}>0$, the second assertion follows from \eqref{eq:reg_clt_true} under $nh^{d+4}\to0$, as in the proof of Theorem~\ref{cor:density_ci}.

\subsection{Proofs for Section~\ref{app:cv_reg}}\label{app:cv_reg_proof}

Throughout this subsection, we use the notation in Appendix~\ref{app:cv_proof}. Under Assumption~\ref{ass:cv_reg}(c), we have $\sup_{q\in\M}\E(|Y|^t|X=q)\leq C$ for $0\leq t\leq4$. Recall that $Z=(X,Y)$ and $Z_i=(X_i,Y_i)$. Let $\epsilon_i:=Y_i-m(X_i)$ and $f_{\min}:=\min_{q\in\M}f(q)>0$. By \eqref{eq:cancellation}, we have $f_{\min}\leq f_h(q)\leq\|f\|_\infty$ for $q\in\M$. For $q\in\M$ and $z=(x,y)\in\M\times\R$, define
\[
 w_h(q):=\frac{f(q)}{f_h(q)^2},\quad
 \zeta_h(q,z):=K_h(q,x)(y-m(q))-b_h(q).
\]
Then, $0<w_h(q)\leq C$ and $\E(\zeta_h(q,Z))=0$. Also, define
\[
 A_m:=\int_\M B_m(q)^2f(q)\,dV(q),\quad v_m(h):=\int_\M\E(\zeta_h(q,Z)^2)w_h(q)\,dV(q).
\]
The following lemma is the regression counterpart of Lemma~\ref{lem:cv_bias}.

\begin{lemma}\label{lem:cv_reg_bias}
Under Assumptions~\ref{ass:cv}(b) and~\ref{ass:cv_reg}, the following hold.
\begin{itemize}
 \item[(a)] For $q\in\M$ and $0<h\leq b$,
 \begin{equation}\label{eq:b_derivative}
  |b_h(q)|+|\dot b_h(q)|\leq Ch^2,\quad|\dot f_h(q)|+|\dot w_h(q)|\leq C.
 \end{equation}
 \item[(b)] $A_m>0$ and $\int_\M b_h(q)^2w_h(q)\,dV(q)=A_mh^4+o(h^4)$ as $h\to0$. Moreover, there exists $c>0$ such that $\int_\M b_h(q)^2w_h(q)\,dV(q)\geq ch^4$ for $0<h\leq b$.
 \item[(c)] $h^dv_m(h)\to R(K)\int_\M\sigma^2(q)\,dV(q)$ as $h\to0$, and $h^dv_m(h)\leq C$ for $0<h\leq b$.
\end{itemize}
\end{lemma}

\begin{proof}
(a) Since $b_h(q)=f_h(q)(m_h(q)-m(q))$ and $f_h(q)\leq\|f\|_\infty$, Lemma~\ref{lem:bias}(b) gives $|b_h(q)|\leq Ch^2$. As in the proof of Lemma~\ref{lem:cv_bias}(a), we have $\dot f_h(q)=\E(\tilde K_h(q,X))$, so that $|\dot f_h(q)|\leq C$ by \eqref{eq:cancellation} with $\tilde K$ in place of $K$. Since $f_h(q)\geq f_{\min}$, this gives $|\dot w_h(q)|\leq C$. Similarly, we have
\[
 \dot b_h(q)=\E\bigl(\tilde K_h(q,X)(Y-m(q))\bigr)=\int_{\|z\|\leq1}\tilde K(\|z\|)\bigl(\psi_m(hz)-\psi_m(0)\bigr)\psi_f(hz)\,dz,
\]
where $\psi_m(z)=m(\Exp_q(z))$ and $\psi_f(z)=f(\Exp_q(z))$. As in the proof of Lemma~\ref{lem:bias}(b), the product $(\psi_m(hz)-\psi_m(0))\psi_f(hz)$ equals $h\,f(q)\,z^\top\nabla\psi_m(0)+O(h^2)$ uniformly over $q\in\M$ and $\|z\|\leq1$. Since $\int_{\R^d}z\tilde K(\|z\|)\,dz=0$ by symmetry, we get $|\dot b_h(q)|\leq Ch^2$.

(b) Since $b_h(q)=f_h(q)(m_h(q)-m(q))$, we have $b_h(q)^2w_h(q)=(m_h(q)-m(q))^2f(q)$. Hence, the expansion follows from the uniform version of Lemma~\ref{lem:bias}(b). Also, the divergence of $f^2\nabla m$ equals $2f^2B_m/\mu_2(K)$, so that the divergence theorem \citep[Chapter~I, Equation~(35)]{Chavel1984} applied to $mf^2\nabla m$ gives
\[
 \frac{2}{\mu_2(K)}\int_\M m(q)f(q)^2B_m(q)\,dV(q)=-\int_\M f(q)^2\|\nabla m(q)\|_q^2\,dV(q),
\]
which is not zero since $\M$ is connected and $m$ is not constant. Hence, $A_m>0$. Since $b_h(q)=\int_\M K_h(q,y)(m(y)-m(q))f(y)\,dV(y)$ and $f$ and $w_h$ are positive, the lower bound follows as in the proof of Lemma~\ref{lem:cv_bias}(b) with \eqref{eq:symmetry} replaced by
\[
 \int_\M\int_\M K_h(q,y)(m(y)-m(q))^2f(q)f(y)\,dV(y)\,dV(q)=-2\int_\M m(q)f(q)b_h(q)\,dV(q).
\]

(c) Since $\E((Y-m(q))^2|X=u)=\sigma^2(u)+(m(u)-m(q))^2$, we have
\[
 \E(\zeta_h(q,Z)^2)=\int_\M K_h(q,u)^2\bigl(\sigma^2(u)+(m(u)-m(q))^2\bigr)f(u)\,dV(u)-b_h(q)^2.
\]
By the uniform version of Lemma~\ref{lem:kernel}(b) with $r=2$ and $\phi=\sigma^2f$, the integral with $\sigma^2(u)$ equals $h^{-d}(R(K)\sigma^2(q)f(q)+o(1))$ uniformly in $q\in\M$. The other terms are bounded by $Ch^{2-d}$ since $|m(u)-m(q)|\leq Ch$ for $\dM(q,u)\leq h$ and $|b_h(q)|\leq Ch^2$. Also, $\sup_{q\in\M}|w_h(q)-1/f(q)|\to0$ by Lemma~\ref{lem:kernel}(b). Hence, $h^dv_m(h)\to R(K)\int_\M\sigma^2(q)\,dV(q)$. By \eqref{eq:cv_kernel}, we have $\E(K_h(q,X)^2)\leq Ch^{-d}f_h(q)\leq Ch^{-d}$. This and $w_h(q)\leq C$ give the bound.
\end{proof}

\subsubsection{Proof of Theorem~\ref{thm:cv_reg}}

\emph{Step 1.} We first consider the random denominators of $\hat m_{-\ell}(X_i)$ for $i\in I_\ell$. Define
\[
 r_n:=\max_{1\leq\ell\leq L}\max_{i\in I_\ell}\sup_{h\in\mathcal H_n}\left|\frac{\hat{f}_{-\ell}(X_i)}{f_h(X_i)}-1\right|.
\]
In this step, we show that $r_n\pto0$ and prove the first assertion. Fix $\ell$ and let $D_\ell(q,h):=\hat{f}_{-\ell}(q)-f_h(q)$. Since $f_h(q)\geq f_{\min}$ and $L$ is fixed, it suffices to show that $\max_{i\in I_\ell}\sup_{h\in\mathcal H_n}|D_\ell(X_i,h)|\pto0$.

Let $\delta_n:=a_n^{d+1}/n$ and $\mathcal G_n:=\{a_n+k\delta_n:k=0,1,\ldots\}\cap\mathcal H_n$. By \eqref{eq:cv_lipschitz}, we have
\[
 \sup_{h\in\mathcal H_n}|D_\ell(q,h)|\leq\max_{h\in\mathcal G_n}|D_\ell(q,h)|+C/n,\quad q\in\M.
\]
For fixed $q$ and $h$, $D_\ell(q,h)$ is an average of $m_\ell$ independent random variables with mean zero. By \eqref{eq:cv_kernel} and $\E(K_h(q,X)^2)\leq Ch^{-d}f_h(q)\leq Ch^{-d}$, their absolute values and variances are bounded by $Ch^{-d}$. Hence, by Bernstein's inequality, there exists $c>0$ such that $\Prob(|D_\ell(q,h)|>t)\leq2\exp(-c\,na_n^dt^2)$ for $q\in\M$, $h\in\mathcal H_n$ and $0<t\leq1$. Since $X_i$ is independent of $\hat f_{-\ell}$ for $i\in I_\ell$, the same bound holds with $q$ replaced by $X_i$. Thus, the union bound gives
\[
 \Prob\Bigl(\max_{i\in I_\ell}\max_{h\in\mathcal G_n}|D_\ell(X_i,h)|>t\Bigr)\leq Cn\delta_n^{-1}\exp(-c\,na_n^dt^2)\to0
\]
since $\delta_n^{-1}\leq n^{2+1/d}$ and $na_n^d/\log n\to\infty$. This gives $r_n\pto0$.

Let $\Omega_n$ denote the event that $r_n\leq1/2$. On $\Omega_n$, we have $\hat{f}_{-\ell}(X_i)\geq f_h(X_i)/2\geq f_{\min}/2$ for all $\ell$, $i\in I_\ell$ and $h\in\mathcal H_n$. Thus, $\mathrm{CV}_m(h)$ is continuous in $h$ by \eqref{eq:cv_lipschitz} and attains its minimum on $\mathcal H_n$. This proves the first assertion since $\Prob(\Omega_n)\to1$.

\emph{Step 2.} Define
\[
 \Phi_{m,n}(h):=\int_\M b_h(q)^2w_h(q)\,dV(q)+\sum_{\ell=1}^L\frac{n_\ell}{n}\frac{v_m(h)}{m_\ell},\quad\Xi_{m,n}:=\frac1n\sum_{i=1}^n\epsilon_i^2,
\]
and $R_{m,n}(h):=\mathrm{CV}_m(h)-\Phi_{m,n}(h)-\Xi_{m,n}$. These are the regression counterparts of $\Phi_{f,n}(h)$, $\Xi_{f,n}$ and $R_{f,n}(h)$, respectively. In Steps~2--4, we show that
\begin{equation}\label{eq:cv_reg_uniform}
 \sup_{h\in\mathcal H_n}\frac{|R_{m,n}(h)|}{\Lambda_n(h)}\pto0.
\end{equation}
For $\ell=1,\ldots,L$, $q\in\M$ and $h\in\mathcal H_n$, let
\[
 N_\ell(q):=\frac{1}{m_\ell}\sum_{j\notin I_\ell}K_h(q,X_j)(Y_j-m(q))=b_h(q)+\frac{1}{m_\ell}\sum_{j\notin I_\ell}\zeta_h(q,Z_j),
\]
$e_\ell(q):=N_\ell(q)/\hat f_{-\ell}(q)$ and $u_\ell(q):=N_\ell(q)/f_h(q)$. Define
\[
 Q_{m,\ell}(h):=\int_\M u_\ell(q)^2f(q)\,dV(q)=\int_\M N_\ell(q)^2w_h(q)\,dV(q),\quad
 Q(h):=\sum_{\ell=1}^L\frac{n_\ell}{n}Q_{m,\ell}(h).
\]
Since $\E(\zeta_h(q,Z))=0$, we have $\E(Q_{m,\ell}(h))=\int_\M b_h(q)^2w_h(q)\,dV(q)+v_m(h)/m_\ell$, so that $\E(Q(h))=\Phi_{m,n}(h)$. Also, let
\[
 T_1(h):=\frac1n\sum_{\ell=1}^L\sum_{i\in I_\ell}u_\ell(X_i)^2-Q(h),\quad
 T_2(h):=-\frac2n\sum_{\ell=1}^L\sum_{i\in I_\ell}\epsilon_i e_\ell(X_i)\one(\Omega_n).
\]
On $\Omega_n$, we have $e_\ell(X_i)=\hat m_{-\ell}(X_i)-m(X_i)$ for $i\in I_\ell$, so that $Y_i-\hat m_{-\ell}(X_i)=\epsilon_i-e_\ell(X_i)$. Also, $e_\ell(X_i)=u_\ell(X_i)/t$, where $t:=\hat f_{-\ell}(X_i)/f_h(X_i)$ satisfies $|t-1|\leq r_n\leq1/2$. Since $|t^{-2}-1|\leq6|t-1|$ for $t\geq1/2$, we have $|e_\ell(X_i)^2-u_\ell(X_i)^2|\leq6r_nu_\ell(X_i)^2$. Thus, expanding the squares in $\mathrm{CV}_m(h)$, we get
\begin{equation}\label{eq:cv_reg_decomp}
 |R_{m,n}(h)|\leq |Q(h)-\E(Q(h))|+|T_1(h)|+|T_2(h)|+6r_n\bigl(Q(h)+|T_1(h)|\bigr)
\end{equation}
on $\Omega_n$. By Lemmas~\ref{lem:cv_reg_bias}(a) and \ref{lem:cv_reg_bias}(c), $\E(Q(h))\leq C\Lambda_n(h)$. Since $r_n\pto0$ and $\Prob(\Omega_n)\to1$, \eqref{eq:cv_reg_decomp} shows that it suffices to prove $\sup_{h\in\mathcal H_n}|S_n(h)|/\Lambda_n(h)\pto0$ for each $S_n\in\{Q-\E(Q),T_1,T_2\}$. Since $f_h(q)\geq f_{\min}$ for $q\in\M$, and $\hat f_{-\ell}(X_i)\geq f_{\min}/2$ for $i\in I_\ell$ on $\Omega_n$, these functions are Lipschitz continuous on $\mathcal H_n$ by \eqref{eq:cv_lipschitz}. Hence, by Lemma~\ref{lem:grid} with $\tau=\rho$, it suffices to show that $\E(S_n(h)^2)$ and $\E(\dot S_n(h)^2)$ are bounded by $Cn^{-2\rho}\Lambda_n(h)^2$ for each $S_n$. We prove this in Steps~3 and~4.

\emph{Step 3.} Note that $\dot N_\ell(q)=\dot b_h(q)+m_\ell^{-1}\sum_{j\notin I_\ell}\dot\zeta_h(q,Z_j)$, where $\dot\zeta_h(q,z)=\tilde K_h(q,x)(y-m(q))-\dot b_h(q)$ for $z=(x,y)$. Hence, by Lemmas~\ref{lem:weight}(a) and \ref{lem:weight}(b) and \eqref{eq:b_derivative}, both $N_\ell$ and $\dot N_\ell$ satisfy the conditions on $\hat N_k$ in Lemma~\ref{lem:quadratic}. Since $w_h$ and $\dot w_h$ are bounded and
\[
 \dot Q_{m,\ell}(h)=2\int_\M N_\ell(q)\dot N_\ell(q)w_h(q)\,dV(q)
                +\int_\M N_\ell(q)^2\dot w_h(q)\,dV(q),
\]
Lemma~\ref{lem:quadratic} gives $\Var(Q_{m,\ell}(h))+\Var(\dot Q_{m,\ell}(h))\leq Cn^{-2\rho}\Lambda_n(h)^2$. Since $Q$ is a weighted average of $Q_{m,1},\ldots,Q_{m,L}$, the same bound holds for $Q$ in place of $Q_{m,\ell}$. This gives the desired bounds for $S_n=Q-\E(Q)$. Lemma~\ref{lem:quadratic} also gives
\begin{equation}\label{eq:N_moment}
 \E(N_\ell(q)^4)+\E(\dot N_\ell(q)^4)\leq C\Lambda_n(h)^2,\quad q\in\M.
\end{equation}

\emph{Step 4.} Given $(Z_j)_{j\notin I_\ell}$, the random variables $u_\ell(X_i)^2-Q_{m,\ell}(h)$ for $i\in I_\ell$ are independent and have mean zero, and the same holds for their derivatives $2u_\ell(X_i)\dot u_\ell(X_i)-\dot Q_{m,\ell}(h)$. Since $L$ is fixed, the Cauchy--Schwarz inequality gives
\[
 \E(T_1(h)^2)+\E(\dot T_1(h)^2)
 \leq\frac Cn\max_{1\leq\ell\leq L}\sup_{q\in\M}\E\bigl(u_\ell(q)^4+\dot u_\ell(q)^4\bigr)
 \leq\frac{C\Lambda_n(h)^2}{n},
\]
where the last inequality follows from $f_h(q)\geq f_{\min}$, \eqref{eq:b_derivative}, the quotient rule and \eqref{eq:N_moment}. Since $\rho<1/2$, this gives the desired bounds for $S_n=T_1$.

Next, given $(Z_j)_{j\notin I_\ell}$ and $(X_i)_{i\in I_\ell}$, the random variables $\epsilon_i e_\ell(X_i)\one(\Omega_n)$ for $i\in I_\ell$ are independent and have mean zero since $\Omega_n$ depends only on $X_1,\ldots,X_n$ and $\E(\epsilon_i|X_i)=0$. The same holds with $e_\ell(X_i)$ replaced by $\dot e_\ell(X_i)$. Since $\E(\epsilon_i^2|X_i)\leq C$ and $\hat f_{-\ell}(X_i)\geq f_{\min}/2$ on $\Omega_n$, the quotient rule and \eqref{eq:cv_derivative} give
\[
 \E(T_2(h)^2)+\E(\dot T_2(h)^2)
 \leq\frac Cn\max_{1\leq\ell\leq L}\sup_{q\in\M}\E\bigl(\dot N_\ell(q)^2+N_\ell(q)^2(1+\tilde f_{-\ell}(q)^2)\bigr),
\]
where $\tilde f_{-\ell}(q):=m_\ell^{-1}\sum_{j\notin I_\ell}\tilde K_h(q,X_j)$. Since $\E(\tilde f_{-\ell}(q))=\dot f_h(q)$ is bounded, Lemma~\ref{lem:quadratic} applied to $\tilde f_{-\ell}(q)-\dot f_h(q)$ gives $\E(\tilde f_{-\ell}(q)^4)\leq C$. Hence, by the Cauchy--Schwarz inequality, \eqref{eq:N_moment} and \eqref{eq:rates}, the right-hand side is bounded by $C\Lambda_n(h)/n\leq Cn^{-2\rho}\Lambda_n(h)^2$. This gives the desired bounds for $S_n=T_2$ and proves \eqref{eq:cv_reg_uniform}.

\emph{Step 5.} By Lemma~\ref{lem:cv_reg_bias} and
\eqref{eq:cv_reg_uniform}, the second assertion follows
as in Step~2 of the proof of Theorem~\ref{thm:cv},
with $A_f$ and $R(K)$ replaced by $A_m$ and
$R(K)\int_\M\sigma^2(q)\,dV(q)$, respectively.
Here, $\int_\M\sigma^2(q)\,dV(q)>0$ by
Assumption~\ref{ass:cv_reg}(b).

\end{document}